\documentclass[a4paper, 10pt, reqno]{amsart}

\usepackage[utf8]{inputenc}
\usepackage[T1]{fontenc}
\usepackage{lmodern}
\usepackage{microtype}
\usepackage{amsmath}
\usepackage{amsthm}
\usepackage{amssymb}
\usepackage{amsfonts}
\usepackage{thmtools}
\usepackage{relsize}
\usepackage[mathscr]{eucal}
\usepackage[linktocpage]{hyperref}
\usepackage[sort,capitalize]{cleveref}
\usepackage{enumitem}			%Elegante Nummerierung
\usepackage[dvipsnames]{xcolor}
\usepackage[msc-links, abbrev, non-sorted-cites]{amsrefs}
\usepackage{todonotes}
\usepackage{caption}
\usepackage{resmes}

\makeatletter
\def\nonumberfootnote{\xdef\@thefnmark{}\@footnotetext}			%Fußnote ohne Nummer
\makeatother

\newcommand{\reptheoremname}{}
\newtheorem*{reptheoreminner}{\reptheoremname}

\definecolor{colorred}{HTML}{B00000}
\definecolor{colorgreen}{HTML}{258300}
\definecolor{colorblue}{HTML}{2e32fa}
\definecolor{coloryellow}{HTML}{cbbb1a}
\hypersetup{colorlinks=true, linkcolor=colorred, citecolor=colorgreen, urlcolor=coloryellow, pdfusetitle=true}

\numberwithin{equation}{section}

\newcommand{\nlC}{{\ensuremath{\textnormal{C}}}}

\newcommand{\rmd}{{\ensuremath{\mathrm{d}}}}
\newcommand{\rme}{{\ensuremath{\mathrm{e}}}}

\newcommand{\rmL}{{\ensuremath{\mathrm{L}}}}

\newcommand{\sfd}{{\ensuremath{\mathsf{d}}}}
\newcommand{\sfe}{{\ensuremath{\mathsf{e}}}}

\newcommand{\sfD}{{\ensuremath{\mathsf{D}}}}

\newcommand{\bdpi}{{\ensuremath{\boldsymbol{\pi}}}}

\newcommand{\bdtau}{{\ensuremath{\boldsymbol{\tau}}}}

\newcommand{\N}{\boldsymbol{\mathrm{N}}}						%Natürliche Zahlen
\newcommand{\Z}{\boldsymbol{\mathrm{Z}}}						%Ganze Zahlen
\newcommand{\R}{\boldsymbol{\mathrm{R}}}						%Reelle Zahlen
\renewcommand{\d}{\,\mathrm{d}}				%Kleines Integral-d

\let\limsup\undefined
\let\liminf\undefined

\DeclareMathOperator*{\limsup}{limsup}		%Limes superior
\DeclareMathOperator*{\liminf}{liminf}		%Limes inferior
\DeclareMathOperator{\supp}{spt}			%Träger
\theoremstyle{definition}
\newtheorem{bump}{Bump}[section]

\theoremstyle{plain}
\newtheorem{theorem}[bump]{Theorem}
\newtheorem{proposition}[bump]{Proposition}
\newtheorem{definition}[bump]{Definition}
\newtheorem{lemma}[bump]{Lemma}
\newtheorem{corollary}[bump]{Corollary}

\theoremstyle{remark}
\newtheorem{remark}[bump]{Remark}
\newtheorem{example}[bump]{Example}

\crefname{theorem}{Theorem}{Theorems}
\crefname{proposition}{Proposition}{Propositions}
\crefname{definition}{Definition}{Definitions}
\crefname{lemma}{Lemma}{Lemmas}
\crefname{corollary}{Corollary}{Corollaries}
\crefname{hypothesis}{Hypothesis}{Hypotheses}
\crefname{remark}{Remark}{Remarks}
\crefname{example}{Example}{Examples}
\crefname{notation}{Notation}{Notations}
\crefname{conjecture}{Conjecture}{Conjectures}

\renewenvironment{example}
  {\begin{oldexample}}
  {\hfill $\blacksquare$\end{oldexample}}

\renewenvironment{remark}
  {\begin{oldremark}}
  {\hfill $\blacksquare$\end{oldremark}}

\crefformat{section}{{§}#2#1#3}
\crefformat{subsection}{{§}#2#1#3}
\crefformat{subsubsection}{{§}#2#1#3}
\crefformat{appendix}{{§}#2#1#3}

\crefmultiformat{theorem}{Theorems #2#1#3}{ and #2#1#3}{, #2#1#3}{, and #2#1#3}
\crefmultiformat{proposition}{Propositions #2#1#3}{ and #2#1#3}{, #2#1#3}{, and #2#1#3}
\crefmultiformat{definition}{Definitions #2#1#3}{ and #2#1#3}{, #2#1#3}{, and #2#1#3}
\crefmultiformat{lemma}{Lemmas #2#1#3}{ and #2#1#3}{, #2#1#3}{, and #2#1#3}
\crefmultiformat{corollary}{Corollaries #2#1#3}{ and #2#1#3}{, #2#1#3}{, and #2#1#3}
\crefmultiformat{hypothesis}{Hypotheses #2#1#3}{ and #2#1#3}{, #2#1#3}{, and #2#1#3}
\crefmultiformat{remark}{Remarks #2#1#3}{ and #2#1#3}{, #2#1#3}{, and #2#1#3}
\crefmultiformat{example}{Examples #2#1#3}{ and #2#1#3}{, #2#1#3}{, and #2#1#3}
\crefmultiformat{notation}{Notations #2#1#3}{ and #2#1#3}{, #2#1#3}{, and #2#1#3}

\crefmultiformat{section}{{§§}#2#1#3}{ and #2#1#3}{, #2#1#3}{, and #2#1#3}
\crefmultiformat{subsection}{{§§}#2#1#3}{ and #2#1#3}{, #2#1#3}{, and #2#1#3}
\crefmultiformat{subsubsection}{{§§}#2#1#3}{ and #2#1#3}{, #2#1#3}{, and #2#1#3}

\crefrangeformat{equation}{#3\textcolor{black}{(}#1\textcolor{black}{)}#4 to #5\textcolor{black}{(}#2\textcolor{black}{)}#6}

\newcommand{\mms}{\mathsf{M}}				%Basisraum
\newcommand{\meas}{\mathfrak{m}}				%Referenzmaß

\newcommand{\Leb}{\mathscr{L}}				%Lebesgue-Maß	
\newcommand{\Ric}{\mathrm{Ric}}				%Ricci-Krümmungstensor
\newcommand{\Cont}{\nlC}					%Stetige Funktionen
\newcommand{\LCC}{\mathrm{LCC}}

\newcommand{\CC}{\mathrm{C}}
\newcommand{\Geo}{\mathrm{Geo}}				%Geodätische

\newcommand{\eval}{\sfe}					%Evaluationsabbildung

\newcommand{\Restr}{\mathrm{restr}}			%Einschränkungsabbildung
\usepackage{blindtext}

\allowdisplaybreaks

\let\oldtocsection=\tocsection

\let\oldtocsubsection=\tocsubsection

\let\oldtocsubsubsection=\tocsubsubsection

\renewcommand{\tocsection}[2]{\hspace{0em}\oldtocsection{#1}{#2}}
\renewcommand{\tocsubsection}[2]{\hspace{1em}\oldtocsubsection{#1}{#2}}
\renewcommand{\tocsubsubsection}[2]{\hspace{2em}\oldtocsubsubsection{#1}{#2}}

\newcommand{\nocontentsline}[3]{}
\newcommand{\tocless}[2]{\bgroup\let\addcontentsline=\nocontentsline#1{#2}\egroup}

\newcommand{\mres}{\mathbin{\vrule height 1.6ex depth 0pt width 0.13ex\vrule height 0.13ex depth 0pt width 1.3ex}}

\renewcommand{\u}{\mathtt{u}}

\allowdisplaybreaks

\makeatletter
\@namedef{subjclassname@2020}{\textup{2020} Mathematics Subject Classification}
\makeatother

\begin{document}

\title[Weighted conformal transformations of metric measure spacetimes]{Weighted conformal transformations of metric measure spacetimes}
\author{Mathias Braun}
%\contrib[...]{...}
\address{Institute of Mathematics, EPFL, 1015 Lausanne, Switzerland}
%\curraddr{...}
\email{\href{mailto:mathias.braun@epfl.ch}{mathias.braun@epfl.ch}}
%\urladdr{...}
\author{Marta Sálamo Candal}
%\dedicatory{...}
\address{University of Vienna, Fakultät für Mathematik, Oskar-Morgenstern-Platz 1, 1090 Vienna, Austria}
\email{\href{mailto:marta.salamo.candal@univie.ac.at}{marta.salamo.candal@univie.ac.at}}
\subjclass[2020]{Primary 
%28A50, %Integration and disintegration of measures 
51F99, %Metric geometry
51K10;    %Synthetic differential geometry
Secondary
35J92, %p-Laplace PDEs
%35Q75, %PDEs of GR
46E36,  %Sobolev (and similar kinds of) spaces of functions on metric spaces; analysis on metric spaces
%49Q22, %Optimal transport
53C18,  %Conformal structures on manifolds
%53C21, %PDE methods; curvature restrictions
53C23,  %Global geometric and topological methods (à la Gromov); differential geometric analysis on metric spaces
53C50, %Global Lorentzian and pseudo-Riemannian geometry
%83C75. %Spacetime singularities, cosmic censorship
83C99.  %None of the above, but in this section
}
\keywords{General relativity; Metric measure spacetime;  Conformal trans\-for\-mation; Sobolev calculus.}
\thanks{MB is supported by the EPFL through a Bernoulli Instructorship. MSC was funded in part by the Austrian Science Fund (FWF) [Grant DOI \href{https://www.fwf.ac.at/en/research-radar/10.55776/EFP6}{10.55776/EFP6}] and the Vienna School of Mathematics. For open
access purposes, the authors have applied a CC BY public copyright license to any author
accepted manuscript version arising from this submission.} 

\begin{abstract}

In this note, we introduce the conformal transformation of a generally non-smooth metric spacetime. Our construction mirrors the smooth case and is based on the causal speed of curves, which leads to a conformal time separation function; we establish its basic properties. Within the first-order Sobolev calculus for metric measure spacetimes developed by Beran--Braun--Calisti--Gigli--McCann--Ohanyan--Rott--S\"amann, we derive transformation rules for the causal speed, the maximal weak subslope and the $p$-d'Alembertian, and we show that the Sobolev-to-steepness property is preserved. We also allow the reference measure to be rescaled by a weight, and study how these objects depend on this change.
\end{abstract}

\maketitle

\thispagestyle{empty}

\tableofcontents

\addtocontents{toc}{\protect\setcounter{tocdepth}{2}}

\section{Introduction}\label{Ch:Intro}

The first contributions to the study of conformal transformations in Riemannian geometry date back to the works of Cotton~\cite{cotton1899}, Schouten~\cite{schouten1921}, and Weyl~\cites{weyl1918,weyl1921}. In Lorentzian geometry, conformal transformations first appeared in the early work of Bateman~\cite{bateman1910}, who identified the conformal group of Minkowski spacetime as the symmetry group of Maxwell's equations. They became a central tool in general relativity with the work of Penrose~\cites{penrose1963,penrose1965zero}, whose conformal compactification gave the first coordinate-independent, geometric description of the asymptotic structure of spacetime. Penrose's construction rests on the fact that conformal changes of the metric leave the causal structure of spacetime unchanged. Conversely, the celebrated theorem of Hawking--King--Malament--McCarthy \cites{hawking-king-mccarthy,malament1977} states that a bijection between distinguishing spacetimes which, together with its inverse, preserves the chronological relation is a smooth conformal isometry. The distinguishing condition is in fact sharp, as pointed out by Malament \cite{malament1977}, who gave an example showing that the conclusion fails if the distinguishing condition is weakened to past or future distinguishing alone. Since the conformal factor is then fixed by the volume, the causal order together with a notion of volume determines the full spacetime geometry; this is the starting point of the causal set approach to quantum gravity initiated by Myrheim~\cite{myrheim1978} and Bombelli--Lee--Meyer--Sorkin~\cite{bombelli-lee-meyer-sorkin1987}.

The Einstein equations are central to general relativity. For $\tilde g = \rme^{2w} g$ on an $n$-dimensional Lorentzian manifold, the Ricci tensor transforms as {\cite[§D]{wald1984}}
\begin{align}\label{Eq:transfRic}
  \Ric_{\tilde g} = \Ric_g - (n-2)\bigl(\nabla \d w - \d w\otimes \d w\bigr)
  - \bigl(\Box_g w + (n-2)\,\vert \d w\vert_g^2\bigr)\, g,
\end{align}
where $\Box_g w = g^{ab}\nabla_a\nabla_b w$. In particular, neither the Ricci tensor nor the scalar curvature is conformally invariant, and hence neither are the Einstein equations, which prescribe the Ricci part of the curvature in terms of the matter content: a conformal rescaling of a vacuum solution in general no longer solves the vacuum equations. On the other hand, a conformal change preserves the causal structure and leaves the \emph{Weyl tensor} (as a $(1,3)$-tensor), the trace-free part of the curvature that describes the free gravitational field, unchanged. Conformal transformations thus separate the part of the curvature constrained by the Einstein equations from the part they leave free. This is the basis of Penrose's conformal compactification \cites{penrose1963,penrose1965zero} and of Friedrich's conformal Einstein field equations \cites{friedrich1981,friedrich1981+,friedrich1983}, a reformulation of the Einstein equations for the rescaled metric which remains regular at conformal infinity and allows one to study the global structure of spacetimes by local methods (see e.g.\ Valiente Kroon \cite{kroon2023}).

In recent years, a systematic metric-geometric approach to general relativity has emerged as a very active field of research. Its roots go back to the causal spaces of Kronheimer--Penrose \cite{kronheimer-penrose1967}, sets endowed with abstract chronological and causal relations, while its modern foundation is the theory of Lorentzian length spaces introduced by Kunzinger--S\"amann \cite{kunzinger-samann2018}. In this work we use the closely related framework of metric measure spacetimes $(\mms,\bdtau,l,\meas)$, modeled on metric measure spaces in positive signature. Here $\bdtau$ is a topology on $\mms$, $l$ is the time separation function and $\meas$ is a reference measure; we refer to $l$ and $\meas$ as the synthetic data of the spacetime.

Within this framework, a natural long-term goal is to carry the relation between conformal transformations and the Einstein equations discussed above over to non-smooth spacetimes. Two elements are needed for this. First, one has to understand how synthetic timelike and null Ricci curvature bounds transform under conformal changes; we return to this question at the end of the introduction. Second, the Hessian and d'Alembertian of the conformal factor, which govern the transformation of the Ricci tensor \eqref{Eq:transfRic}, must be given a meaning in low regularity.

As for the second ingredient, a first-order Sobolev calculus for metric measure spacetimes was recently developed by Beran et al.\ \cite{beran-braun-calisti-gigli-mccann-ohanyan-rott-samann+-}, in analogy with the calculus of Ambrosio--Gigli--Savar\'e \cite{ambrosio-gigli-savare2014-calculus} on metric measure spaces. Among other things, it yields a comparison theorem for a nonlinear $p$-d'Alembertian under the timelike measure contraction property, which was subsequently refined by Braun \cite{braun2024++} to an exact representation of the d'Alembertian of Lorentz distance functions. These results constitute the first steps towards a second-order calculus on metric measure spacetimes. However, a complete second-order theory is not yet available; in particular, a notion of Hessian and a d'Alembert operator applicable to a general conformal factor are still missing.

In positive signature, conformal transformations of metric measure spaces were studied by Han \cite{han2019}, building on Sturm's analysis of curvature-dimension conditions under conformal changes \cite{sturm2018}. In the Lorentzian setting, conformal transformations of Lorentzian pre-length spaces were recently introduced by Manzano--Mosani--S\"amann--Zoghlami \cite{manzano-mosani-samann-zoghlami2025} (who also treat metric spaces) via a notion of conformal length. There is also earlier work by Ebrahimi--Vatandoost--Pourkhandani \cite{ebrahini-vatandoost-pourkhandani2023}; however, their conformal time separation function fails to satisfy the reverse triangle inequality.

As a first step towards this long-term goal, the purpose of this work is two-fold. Since the first-order Sobolev calculus of Beran et al.\ \cite{beran-braun-calisti-gigli-mccann-ohanyan-rott-samann+-} is built on metric measure spacetimes, our first goal is to propose a notion of conformal transformations in this framework. Our approach builds on the causal speed of curves (cf.\ \cref{Def:CausalSpeed} below), in analogy with the role of the metric speed in Han's work \cite{han2019}. We address the compatibility with the notion of Manzano--Mosani--S\"amann--Zoghlami \cite{manzano-mosani-samann-zoghlami2025} in \cref{Sec: appendix}. Our second goal is to study how the elements of the Sobolev calculus change under such transformations, providing a first bridge towards a second-order calculus and the study of conformal transformations within it. To this end, we first describe how the synthetic data of a metric measure spacetime transform, starting with the time separation function.

\begin{definition}[Conformal time separation function, \cref{Def:Conformal trafo}] 
The \emph{conformal time separation function} with continuous $\log$-conformal factor $w\colon\mms\to\R$ is the function $\smash{\rme^w\odot l \colon\mms^2\to \R_+\cup\{-\infty,\infty\}}$ defined by
\begin{align*}
\rme^w\odot l(x,y) &:= \sup\!\Big\lbrace\Big[\!\int_{[0,1]}  \rme^{qw(\gamma_t)}\,\big\vert\dot\gamma_t\big\vert^q\d t\Big]^{1/q} : \gamma\in \LCC_{x,y}([0,1];\mms)\Big\rbrace,
\end{align*}
for some (equivalently, any) $q\in (0,1]$, see \cref{Pr:indexp}.
\end{definition}

In the smooth setting, this definition agrees with the time separation function induced by the conformal metric $\langle\cdot,\cdot\rangle^w := \smash{\rme^{2w}\,\langle\cdot,\cdot\rangle}$ of a Lorentzian metric $\langle\cdot,\cdot\rangle$. The exponent $q$ plays the role of the exponent $2$ in the Dirichlet energy in positive signature. For $q=1$ the functional is invariant under reparametrization, so its maximizers are unique only up to reparametrization. For $q<1$ the integrand is strictly concave in the speed, and Jensen's inequality shows that, among the reparametrizations of a given curve, only those of constant conformal speed attain the supremum; this convention is standard in Lorentzian optimal transport (see e.g.\ McCann \cite{mccann2020} and \cref{Re:Compatibility}). In \cref{Pr:indexp} we show that the definition of the conformal time separation function does not depend on $q$, which justifies the notation $\rme^w\odot l$.

We study several properties of the conformal time separation function. Under appropriate hypotheses, we obtain
\begin{itemize}
    \item $\rme^w\odot l$ satisfies the reverse triangle inequality (cf.\ \cref{Pr:Reverse});
    \item causality is preserved under conformal transformation (cf.\ \cref{Pr: causality}), and chronology is preserved if $l$ is intrinsic (cf.\ \cref{Le:Caus});
    \item if $l$ is lower (resp.\ upper) semicontinuous, then $\rme^w\odot l$ is lower (resp.\ upper) semicontinuous (cf.\ \cref{Pr: LSC}, resp.\ \cref{Pr:USC}).
\end{itemize}

We also treat the second element of the synthetic data, the reference measure. A conformal change of a smooth $n$-dimensional metric rescales the volume measure by $\rme^{nw}$, without changing its support. Since the reference measure of a metric measure spacetime is independent of the time separation function and no intrinsic dimension is available, this leads in the synthetic setting to \emph{weighted conformal transformations}, in which the measure is multiplied by $\rme^v$ for a continuous and bounded function $v\colon \mms\to\R$.

In the smooth setting, the behaviour of the main geometric and analytic objects under conformal changes of the metric is classical (see e.g.\ {\cite[§D]{wald1984}}). This provides precise predictions for how their non-smooth counterparts should transform, which we verify within the framework of Beran et al.\ \cite{beran-braun-calisti-gigli-mccann-ohanyan-rott-samann+-} for weighted conformal transformations. A similar study was carried out by Han \cite{han2019} in positive signature.

We now present the main results. Let $w\colon \mms\to\R$ be continuous, and let $v\colon \mms\to\R$ be continuous and bounded. We denote by $(\mms,\bdtau,\smash{\rme^w\odot l},\rme^v\,\meas)$ the metric measure spacetime obtained via weighted conformal transformation. Under appropriate assumptions in each case, we show the following:
\begin{itemize}
    \item for any causal curve $\gamma:[0,1]\to\mms$, the causal speed transforms as (\cref{Pr:Causalspeedchange})
    \begin{align*}
        \vert \dot\gamma\vert_{w} = \rme^{w\circ \gamma}\,\vert\dot\gamma\vert\quad\Leb^1\textnormal{-a.e.};
    \end{align*}
    \item for any causal function $f:\mms\to\bar{\R}$, its maximal weak subslope transforms as (\cref{Pr: maximal weak subslope})
    \begin{align*}
        \vert \rmd f\vert_{v,w}=\rme^{-w}\,\vert \rmd f\vert\qquad \mathfrak{m}\text{-a.e.};
    \end{align*}
    \item the weighted conformally transformed metric measure spacetime satisfies the Sobolev-to-steepness property (\cref{Pr:sobtostep});
    \item on a suitable open set $U\subset\mms$, the $p$-d'Alembert operator transforms distributionally as (\cref{Pr:dAlembert})
    \begin{align*}
        \rme^{v-pw}\,\square_p\u + \rmd^+(v-pw)(\nabla\u)\,\vert\rmd\u\vert_{v,w}^{p-2}\,\rme^v\,\mathfrak{m} \;\subset\; \square_p^{v,w}\u.
    \end{align*}
    Here, $\u$ is a causal function, $\square_p\u$ and $\square_p^{v,w}\u$ denote the set of $p$-d'Alembertians of $\u$ (cf.\ \cref{Def: p d'alembertian}) with respect to $(l,\meas)$ and $(\rme^w\odot l,\rme^v\,\meas)$, respectively.
\end{itemize}

Our results are a first step towards the long-term goal described above, and several questions remain open. The most immediate one is how synthetic Ricci curvature bounds behave under weighted conformal transformations. This concerns, first, the timelike curvature-dimension conditions of Cavalletti--Mondino \cite{cavalletti-mondino2020} (see also Braun--McCann \cite{braun-mccann2023} for variable curvature bounds), which build on the optimal transport characterizations of McCann \cite{mccann2020} and Mondino--Suhr \cite{mondino-suhr2022} and are modeled on the CD condition of Sturm \cites{sturm2006-i,sturm2006-ii} and Lott--Villani \cite{lott-villani2009}. Second, it concerns the two-sided bounds of Mondino--Suhr \cite{mondino-suhr2022}, which encode the full Einstein equations and lead to a synthetic formulation of the vacuum Einstein equations. Third, it concerns the null energy condition, characterized in smooth spacetimes by McCann \cite{mccann2023-null}, Ketterer \cite{ketterer2024} and Cavalletti--Manini--Mondino \cite{cavalletti-manini-mondino2025}, and formulated synthetically by Ketterer \cite{ketterer2024} and Cavalletti--Manini--Mondino \cite{cavalletti-manini-mondino2026}. In positive signature, there exist several works in this direction. Sturm \cite{sturm2018} derived transformation results for the curvature-dimension conditions of Bakry--\'Emery as well as for those of Lott--Sturm--Villani \cites{sturm2006-i,sturm2006-ii,lott-villani2009}. Using these techniques, Han \cite{han2019} addressed the transformation of the curvature-dimension condition under conformal transformations on $\operatorname{RCD}^*$ spaces and obtained estimates for the curvature bounds. Moreover, regarding sectional curvature, Lytchak--Stadler \cite{lytchak2017conformal} showed that the class of $\operatorname{CAT}(0)$ spaces is closed under suitable conformal transformations. Results of this type in the Lorentzian setting will also require the second-order calculus discussed above.

Another natural question is whether a Hawking--King--Malament--McCarthy-type correspondence between causal structure and conformal class persists in low regularity, given that causality theory largely survives the passage to this setting. The isometric part of this correspondence already has a counterpart for metric measure spacetimes in the work of Beran et al.\ \cite[Thm.~5.16]{beran-braun-calisti-gigli-mccann-ohanyan-rott-samann+-}; there, in contrast to the smooth case \cites{hawking-king-mccarthy,malament1977}, the non-trivial implication is the converse one.

\section{Conformal transformations}\label{Ch:ConformalTrans}

\subsection{Conventions}\label{Sec: conventions} In the sequel, we will consistently use the infinity convention $-\infty + a := a + (-\infty) := -\infty$ for every $\smash{a\in\R_+\cup\{-\infty,\infty\}}$. Moreover, given any positive  number $b$, we set $b/0:= \infty$, $b\, \infty := \infty$, and  $b/\infty := 0$. Given a nonzero number $q$ no larger than one, we define $\smash{0^q}$, $\smash{0^{1/q}}$, $\smash{\infty^q}$, or $\smash{\infty^{1/q}}$ as $0$ or $\infty$ in the following way depending on the sign of $q$: for $q>0$, $\smash{0^q}=\smash{0^{1/q}}:=0$ and $\smash{\infty^q}=\smash{\infty^{1/q}}:=\infty$; for $q<0$, $\smash{0^q}=\smash{0^{1/q}}:=\infty$ and $\smash{\infty^q}=\smash{\infty^{1/q}}:=0$. Moreover, we establish $0/0:=+\infty$ and $0\cdot(\pm\infty):=0$. We  also confine ourselves to the standard conventions $\sup\emptyset := -\infty$ and $\inf\emptyset :=\infty$.

\subsection{Metric spacetimes and causal speed}\label{Sec: mms}

We will work on \emph{metric spacetimes} as in the setting of Beran et al.\ {\cite{beran-braun-calisti-gigli-mccann-ohanyan-rott-samann+-}}, which we review in this section. This setup was based on Minguzzi--Suhr's theory of bounded Lorentzian spaces \cite{minguzzi-suhr2022}, which in turn adapts Kunzinger--S\"amann's Lorentzian length spaces \cite{kunzinger-samann2018} (see also §\ref{Sec: appendix}).

\begin{definition}[Metric spacetime]\label{Def:ms}
   A \emph{metric spacetime} is a tuple $(\mms,\bdtau,l)$ consisting of a set $\mms$ equipped with a Polish topology $\bdtau$ and a \emph{signed time separation function} $l:\mms\times\mms\to\{-\infty\}\cup[0,\infty]$ which is zero on the diagonal and satisfies the reverse triangle inequality, namely for all $x,y,z\in\mms$
\begin{align*}
    l(x,z) \geq l(x,y)+l(y,z).
\end{align*}

\end{definition}

Note that, in general, we do not require any further compatibility between the topology $\bdtau$ and the time separation function $l$, that is, we do not assume $l$ to be (semi-)continuous in this topology. In later sections, we will require that the chronological cones form a sub-basis of $\bdtau$.

We use the time separation function to define the transitive relations $\{l\geq0\}$ and $\{l>0\}$, called \emph{causal} and \emph{chronological} relations, and denoted by $\leq$ and $\ll$, respectively. We use the standard letters $J$ and $I$ to denote their \emph{causal} and \emph{chronological futures} and \emph{pasts}. An \emph{emerald} is a set of the form $J(K_0,K_1) := J^+(K_0)\cap J^-(K_1)$, where $K_0,K_1\subseteq X$ are compact. If $K_0$ and $K_1$ are pointed sets, the emerald is called a \emph{diamond}.

A metric spacetime is said to be \emph{globally hyperbolic} if the causal relation is closed and it has compact emeralds.

A curve $\gamma:[0,1]\to\mms$ is called \emph{causal} if $\gamma_s\leq\gamma_t$ for all $s\leq t$. It is called \emph{timelike} if $s<t$ implies $\gamma_s\ll\gamma_t$. 

A set $U\subseteq\mms$ is called \emph{causally convex} if for all $x,y\in U$ such that $x\leq y$, $J^+(x)\cap J^-(y)\subseteq U$.

We say that $(\mms,\bdtau,l)$ is \emph{forward (complete)} if every non-decreasing sequence $(y_i)_{i\in\Z}\subset\mms$ that is order-bounded, i.e.\ $x\leq y_i\leq y_{i+1}\leq z$ for some $x,z\in\mms$ admits a future limit $y_{+\infty}=\lim_{i\to\infty}y_i$. Similarly, we say $(\mms,\bdtau,l)$ is \emph{backward (complete)} if every such sequence admits a past limit $y_{-\infty}=\lim_{i\to-\infty}y_i$. These notions were already present in many previous works (see eg.\ Bombelli \cite{bombelli2000} in causal set theory, or Martin--Panangaden \cite{martin-panangaden2006}, who track the idea back to theoretical computer science). 
Both notions of completeness together serve as an order-theoretic generalization for global hyperbolicity, which is more appropriate for infinite-dimensional settings. In a Lorentzian manifold with smooth metric tensor, Martin--Panangaden \cite{martin-panangaden2006} showed that global hyperbolicity implies both forward and backward completeness. It was recently shown that the converse holds, first under closedness of the causal relation \cite{ohanyan-salamocandal2026}, and subsequently without this assumption by Minguzzi \cite{minguzzi2026}. More recently, Minguzzi \cite{minguzzi2026+} addressed this equivalence in the abstract setting of continuous posets, which covers the case of low regularity spacetimes.  
However, in the more general framework of metric spacetimes, one assumes only forwardness or backwardness, since  Gigli {\cite[§2.4.3]{gigli2025hyperbolic}} expressed that a two-sided completion leads to undesirable structures from the analytic point of view. For this reason, in order to work in full generality, in this work we fix a forward metric spacetime, unless stated otherwise.

\subsubsection{Causal speed}
Here we revise the Lorentzian analog of the metric notion of speed of absolutely continuous curves introduced by Beran et al.\ \cite{beran-braun-calisti-gigli-mccann-ohanyan-rott-samann+-}. Since we assume $\mms$ to be forward complete, the regularity of causal curves in this work is set to be left-continuous, and the space of all such curves is denoted by $\LCC([0,1];\mms)$. Here and in the sequel, given $x,y\in\mms$ we define $\LCC_{x,y}([0,1];\mms)$ as the set of all $\gamma\in \LCC([0,1];\mms)$ with $\gamma_0=x$ and $\gamma_1 = y$. Equipped with the distance
\begin{align*}%\label{Eq:sfD def}
\sfD(\gamma,\eta):=\sfd(\gamma_0,\eta_0)+\int_0^1\sfd(\gamma_t,\eta_t)\,\d t,
\end{align*}
where $\sfd$ is a bounded distance inducing $\bdtau$, $\LCC([0,1];\mms)$ is a Polish metric space, provided that $(\mms,\bdtau,l)$ is forward complete {\cite[Prop.\ 2.29]{beran-braun-calisti-gigli-mccann-ohanyan-rott-samann+-}}.

In what follows, compactness of certain sequences in $\LCC([0,1];\mms)$ will be needed (cf.\ \cref{Pr:USC}). We say that $(\mms,\bdtau,l)$ \emph{admits limit curves} if the following holds: for all compact subsets $A,B\subset\mms$, the set $\{\gamma\in\LCC([0,1];\mms):\ \gamma_0\in A,\ \gamma_1\in B\}$ is compact in $(\LCC([0,1];\mms),\sfD)$. Note that many reasonable examples satisfy this property, such as globally hyperbolic metric spacetimes, as a consequence of the limit curve theorem in the form of Beran et al. {\cite[Thm.\ 2.30]{beran-braun-calisti-gigli-mccann-ohanyan-rott-samann+-}}.

The following result summarizes the concept of \emph{causal speed} of a left-continuous causal curve. For details, see {\cite[§2.4]{beran-braun-calisti-gigli-mccann-ohanyan-rott-samann+-}}.

\begin{theorem}[Causal speed]\label{Th:Causal speed}
Let $\gamma:[0,1]\to\mms$ be a causal curve with $l(\gamma_0,\gamma_1)<\infty$. The limit
\begin{align}\label{Eq:causalspeed}
    \vert\dot{\gamma}_t\vert:=\lim_{n\to\infty}\frac{l(\gamma_{r_n},\gamma_{s_n})}{s_n-r_n}
\end{align}
exists for $\Leb^1\resmes[0,1]$-a.e. $t\in(0,1)$ and all sequences $(r_n)_{n\in\N},(s_n)_{n\in\N}$ in $[0,1]$ such that $r_n\uparrow t$, $s_n\downarrow t$, and $r_n<s_n$ for all $n\in\N$. Moreover, the limit is $\Leb^1\resmes[0,1]$-a.e.\ independent of the choice of such sequences. This is the $\Leb^1\resmes[0,1]$-a.e.\ maximal measurable function satisfying that the integral on any interval $[s,t]\subseteq[0,1]$ is bounded above by $l(\gamma_s,\gamma_t)$, i.e.\ 
\begin{align*}
    \int_s^t\vert\dot{\gamma}_r\vert\,\d r\leq l(\gamma_s,\gamma_t),\quad0\leq s<t\leq 1.
\end{align*}
\end{theorem}

\begin{definition}[Causal speed]\label{Def:CausalSpeed}
    We call the function $\vert\dot{\gamma}\vert$ the \emph{causal speed of $\gamma$}.
\end{definition}

Note that, for $q\in(0,1]$, Jensen's inequality yields
\begin{align}\label{Eq:JensenIneq}
     \Big[\!\int_s^t\vert\dot{\gamma}_r\vert^q\,\d r\Big]^{1/q}\leq \int_s^t\vert\dot{\gamma}_r\vert\,\d r\leq l(\gamma_s,\gamma_t),\quad0\leq s<t\leq 1.
\end{align}

\begin{remark}[Left-continuous representatives]\label{Re:Leftright} Since we are working on a forward spacetime, every causal curve $\gamma\colon[0,1]\to \mms$ admits a left-continuous causal version $\smash{\gamma^\rmL\colon [0,1]\to\mms}$, which coincides with $\gamma$ at co-countably many points (which are clearly unique); moreover, their respective causal speeds satisfy
\begin{align}\label{Eq:Cspeedequ}
    \big\vert\dot\gamma\big\vert =\big\vert\dot\gamma^\rmL\big\vert\quad\Leb^1\textnormal{-a.e.}
\end{align}
The first statement easily follows since $\gamma$ is continuous at co-countably many points, cf.~Beran et al.~\cite{beran-braun-calisti-gigli-mccann-ohanyan-rott-samann+-}*{Lem.~2.27}, and the hypothesized forward completeness of $(\mms,\bdtau,l)$. The identity \eqref{Eq:Cspeedequ} follows from this and \cref{Th:Causal speed}. In general, $\gamma^\rmL_1\le\gamma_1$ with possibly strict inequality. If the endpoint has to be preserved, one may instead consider, for $\varepsilon\in(0,1)$, the $\varepsilon$-concatenation of $\gamma^\rmL$ with the constant curve at $\gamma_1$, which is a left-continuous causal curve from $\gamma_0$ to $\gamma_1$.

The same conclusions hold in a backward spacetime by replacing left- by right-continuous.
\end{remark}

Although the causal speed is defined locally through the time separation function, the latter need not be recoverable from the causal speeds of causal curves. The following notion of intrinsicness characterizes those metric spacetimes for which this reconstruction is possible.

\begin{definition}[Intrinsicness]\label{Def:intrinsic} Let $q\in(0,1]$. We say that the metric spacetime $(\mms,\bdtau,l)$ is \emph{$q$-intrinsic} if for all $x,y\in\mms$,
\begin{align*}
l(x,y) = \sup\!\Big\lbrace\!\Big[\!\int_{[0,1]} \big\vert\dot\gamma_t\big\vert^q\d t\Big]^{1/q}: \gamma\in\LCC_{x,y}([0,1];\mms)\Big\rbrace.
\end{align*}

\end{definition}

It is immediate to check that intrinsicness is monotone in $q$, namely, if $(\mms,\bdtau,l)$ is $q$-intrinsic, then, as a consequence of Jensen's inequality, it is also $q'$-intrinsic for all $q'>q$. Below (cf.\ \cref{cor:intrinsicness}) we show that intrinsicness is actually independent of the choice of exponent $q\in(0,1]$.

\begin{remark}[Admissible class of curves I, cf.~\cref{Re:II}]\label{Re:I} By \cref{Re:Leftright}, we easily obtain that if $l$ is $q$-intrinsic for $q\in (0,1]$, every $x,y\in \mms$ satisfy
\begin{align*}
    l(x,y) &= \sup\!\Big\{\Big[\!\int_{[0,1]} \big\vert\dot\gamma_t\big\vert^q\d t\Big]^{1/q} :\gamma:[0,1]\to\mms,\ \gamma_0=x,\ \gamma_1=y\Big\}.
\end{align*}
This justifies the choice of $\LCC_{x,y}([0,1];\mms)$ as the admissible class of curves in the definition of $q$-intrinsicness of $l$. 
\end{remark}

\begin{remark}[Compatibility with the smooth setting]\label{Re:Compatibility} Let $(M,g)$ be a smooth spacetime. As observed by McCann {\cite[p.\ 5]{mccann2020}}, one can obtain the canonical time separation function, which is classically defined for $q=1$, by using an arbitrary exponent $q\in(0,1]$ in the following way 
\begin{align*}
    l(x,y) = \sup\!\Big\{\Big[\!\int_{[0,1]} \big\lVert\dot\gamma_t\big\rVert^q\d t\Big]^{1/q} : \gamma\colon [0,1]\to M \textnormal{ smooth causal curve}\qquad\qquad&\\
    \textnormal{with }\gamma_0=x\textnormal{ and }\gamma_1=y\Big\},&
\end{align*}
where $\lVert\dot{\gamma}_t\rVert=\sqrt{g(\dot{\gamma}_t,\dot{\gamma}_t)}$ is the Lorentzian norm induced by the metric tensor. Compatibility of the Lorentzian norm with the causal speed introduced in Theorem \ref{Th:Causal speed} follows easily by Beran et al.~\cite{beran-braun-calisti-gigli-mccann-ohanyan-rott-samann+-}*{§A.1} under the further assumption of strong causality. Thus, a smooth strongly causal spacetime is $q$-intrinsic in the sense of Definition \ref{Def:intrinsic}.
\end{remark}

We explore now basic constructions involving causal curves and how these affect the causal speed.

\begin{remark}[Concatenations]\label{Re:Beh conc} A standard construction which will be useful for our purposes is the concatenation of curves. To this aim, let $\alpha,\beta\in \LCC([0,1];\mms)$ with $\alpha_1\leq\beta_0$, but not necessarily obeying $\alpha_1 = \beta_0$. Given a parameter $\lambda\in (0,1)$, we define a new curve $\gamma\in\LCC([0,1];\mms)$ --- occasionally denoted by $\alpha\cup_\lambda\beta$ --- by
\begin{align*}
    \gamma_t := \begin{cases}
        \alpha_{t/\lambda} & \textnormal{if }t \leq \lambda,\\
        \beta_{(t-\lambda)/(1-\lambda)} & \textnormal{otherwise}.
    \end{cases}
\end{align*}
Straightforward calculations using \cref{Th:Causal speed} yield
\begin{align*}
    \big\vert\dot\gamma_t\big\vert = \begin{cases}
        \displaystyle\frac{1}{\lambda}\,\big\vert\dot\alpha_{t/\lambda}\big\vert & \textnormal{if } t\leq \lambda,\\
        \displaystyle\frac{1}{1-\lambda}\,\big\vert\dot\beta_{(t-\lambda)/(1-\lambda)}\big\vert & \textnormal{otherwise},
    \end{cases}%\tag*{$\blacksquare$}
\end{align*}
for $\Leb^1$-a.e.~$t\in[0,1]$.
\end{remark}

\subsection{Conformal time separation function} 

In this section, we propose a notion of conformal time separation function based on the causal speed of left-continuous causal curves. Other notions have been previously introduced in the context of Lorentzian length spaces by Manzano--Mosani--S\"amann--Zoghlami \cite{manzano-mosani-samann-zoghlami2025} (cf.\ \cref{Sec: appendix}).

\begin{definition}[Conformal time separation function]\label{Def:Conformal trafo} The \emph{conformal time separation function} with continuous $\log$-conformal factor $w\colon\mms\to\R$ is the function $\smash{\rme^w\odot l \colon\mms^2\to \R_+\cup\{-\infty,\infty\}}$ defined by
\begin{align*}
\rme^w\odot l(x,y) &:= \sup\!\Big\lbrace\Big[\!\int_{[0,1]}  \rme^{qw(\gamma_t)}\,\big\vert\dot\gamma_t\big\vert^q\d t\Big]^{1/q} : \gamma\in \LCC_{x,y}([0,1];\mms)\Big\rbrace,
\end{align*}
for any $q\in (0,1]$.
\end{definition}

\begin{remark}[Comparison with spacetime geometry] 
Clearly, the above definition is tailored to mimic the time separation function induced by the conformal change $\langle\cdot,\cdot\rangle^w := \smash{\rme^{2w}\,\langle\cdot,\cdot\rangle}$ of a Lorentzian metric $\langle\cdot,\cdot\rangle$ on a smooth topological manifold by a continuous $\log$-conformal factor $w$ thereon. In particular, by \cref{Pr:Causalspeedchange} below and \cref{Re:Compatibility}, the above synthetic notion recovers the classical conformal time separation function (with smooth $\log$-conformal factor). The occurrence of the parameter $q$ is well-motivated from the  contributions of McCann \cite{mccann2020}, Minguzzi  \cite{minguzzi2019-causality}, and Mondino--Suhr \cite{mondino-suhr2022}: if it is strictly less than one,  the $q$-dependent Lagrangian   from \cites{mccann2020,minguzzi2019-causality,mondino-suhr2022} induced by $\smash{\langle\cdot,\cdot\rangle^w}$ (with an appropriate prefactor) is   \emph{strictly} concave on each tangent space.
\end{remark}

\begin{remark}[On the exponent $q$]\label{Rem:exponent}
    We show in \cref{Pr:indexp} the independence of the conformal time separation function from the exponent $q\in(0,1]$ chosen on the left-hand side, which justifies the notation in \cref{Def:Conformal trafo}. 
    
    In general, throughout this work, we will fix $q=1$ in the definition of $\rme^w\odot_q l(x,y)$, in order to simplify the computations. However, some results require to work with $q<1$. In those cases, we will employ the notation $\rme^w\odot_q l(x,y)$ to specify which exponent $q\in(0,1]$ we work with.
\end{remark}

\begin{remark}[Admissible class of curves II, cf.~\cref{Re:I}]\label{Re:II} Since we work on a forward spacetime, it is justified to choose left-continuous causal paths as the admissible class of curves for the supremum in \cref{Def:Conformal trafo}. 
\end{remark}

The following result studies the independence of the conformal time separation function from the exponent $q$, which justifies its absence in the notation for $\smash{\rme^w\odot l}$ in \cref{Def:Conformal trafo}.

\begin{proposition}[Independence of exponent $q$]\label{Pr:indexp}
    Let $w\colon\mms\to\R$ be a continuous $\log$-conformal factor, and let $q\in (0,1)$ be an exponent. Then
\begin{align*}
\rme^w\odot_q l(x,y)=\rme^w\odot_1 l(x,y).
\end{align*}
In particular, the conformal time separation function is independent of the choice of exponent.
\end{proposition}
\begin{proof}
  Let $x,y\in\mms$. As an immediate consequence of Jensen's inequality, we have
  \begin{align*}
      \rme^w\odot_q l(x,y)\leq\rme^w\odot_1 l(x,y).
  \end{align*}

  To show the other inequality, we need to consider different cases.

  If $l(x,y)=-\infty$, then $\LCC_{x,y}([0,1];\mms)=\emptyset$, which in turn yields $\rme^w\odot_q l(x,y)=\rme^w\odot_1 l(x,y)=-\infty$, as desired.
  
  If $l(x,y)=0$, \eqref{Eq:JensenIneq} yields $\vert\dot\gamma_t\vert=0$ a.e.\ $t\in[0,1]$ for every $\gamma\in\LCC_{x,y}([0,1];\mms)$. Then $\rme^w\odot_q l(x,y)=\rme^w\odot_1 l(x,y)=0$, and the result follows.
  
  Consider now the case $l(x,y)\in(0,\infty)$. Let $\gamma\in\LCC_{x,y}([0,1];\mms)$ be such that
  \begin{align*}
\int_{[0,1]}\rme^{qw(\gamma_t)}\,\vert\dot\gamma_t\vert^q\,\d t>0.
  \end{align*}
  If such a curve did not exist, then the same argument as in the above paragraph yields $\rme^w\odot_q l(x,y)=\rme^w\odot_1 l(x,y)=0$, and the result follows.

  We claim that there exists a reparametrization of $\gamma$ that yields a left-continuous causal curve that is a better competitor for the supremum defining $\smash{\rme^w\odot_q l(x,y)}$. This competitor gives the same contribution as $\gamma$ to the definition of $\smash{\rme^w\odot_1 l(x,y)}$.

 In order to show the claim, we introduce some notation. For any causal curve $\beta\in\LCC([0,1];\mms)$, set
 \begin{align*}
     A(\beta)&:=\Big[\int_{[0,1]}\rme^{qw(\beta_t)}\,\vert\dot\beta_t\vert^q\,\d t\Big]^{1/q},\\
B(\beta)&:=\int_{[0,1]}\rme^{w(\beta_t)}\,\vert\dot\beta_t\vert\,\d t.
 \end{align*}

For the fixed curve $\gamma$, consider the weighted length defined by $L_w:=B(\gamma)$. As a consequence of \eqref{Eq:JensenIneq}, it is positive. On the other hand, depending on the behaviour of $w$, it could be finite or $+\infty$.

\textbf{Case 1: $L_w<+\infty$}. Let us consider first the case where $L_w<+\infty$. The weighted length is used to build the normalized conformal length
  \begin{align*}
      \varphi(t):=\frac{1}{L_w}\,\int_0^t \rme^{w(\gamma_r)}\,\vert\dot\gamma_r\vert\,\d r.
  \end{align*}
Note that $\varphi$ is absolutely continuous, as it is defined as the integral of a non-negative function in $L^1([0,1])$. Furthermore, using Lebesgue's differentiation theorem, $\varphi$ is differentiable for a.e.\ $t\in[0,1]$, and, whenever its derivative exists, it is given by
  \begin{align*}
      \varphi'(t)=\frac{1}{L_w}\,\rme^{w(\gamma_t)}\,\vert\dot\gamma_t\vert.
  \end{align*}
  Note that $\varphi'(t)=0$ if and only if $\vert\dot\gamma_t\vert=0$.

Finally, we build a suitable reparametrization of $\gamma$ by means of the left-continuous generalized inverse, given, for $s\in[0,1]$, by
  \begin{align*}
      \psi(s):=\inf\{t\in[0,1]:\ \varphi(t)\geq s\}.
  \end{align*}

  It is easy to check that $\varphi(\psi(s))=s$ for every $s\in[0,1]$, and that $\psi$ is strictly increasing and left-continuous. Its set of discontinuities $D$ consists of those $s\in[0,1)$ for which $\varphi^{-1}(s)$ is a nondegenerate interval, and is therefore at most countable. Moreover, $\psi(\varphi(t))\leq t$ for every $t\in[0,1]$, with equality unless $\varphi$ is constant on $[t-\varepsilon,t]$ for some $\varepsilon>0$. In particular, $\psi(1)\leq 1$, and equality does not necessarily hold.

  Consider the curve $\eta:=\gamma\circ\psi$. It is causal and left-continuous, since $\psi$ is strictly increasing and left-continuous and $\gamma$ is causal and left-continuous. Through \cref{Th:Causal speed}, we can compute its causal speed, and obtain that the weighted causal speed $\rme^{w(\eta_s)}\vert\dot\eta_s\vert$ equals $L_w$ for a.e.\ $s\in[0,1]$. To this end, consider the $\Leb^1$-negligible set (cf.\ \cref{Th:Causal speed})
\begin{align*}
    Z_1&:=[0,1]\setminus\{t\in[0,1]:\ \varphi\text{ is differentiable at }t\text{, }\\
    &\qquad\qquad\qquad\qquad\qquad\qquad\qquad\varphi'(t)=e^{w(\gamma_t)}\,\vert\dot\gamma_t\vert/L_w\text{ and \eqref{Eq:causalspeed} holds for }\gamma\}.
\end{align*}
Note that $\varphi(Z_1)$ is also $\Leb^1$-negligible, as a consequence of Luzin's N-property of the absolutely continuous function $\varphi$. Furthermore, let
\begin{align*}
    Z_2:=\{t\in[0,1]\setminus Z_1:\ \varphi'(t)=0\}.
\end{align*}
Note that $Z_2$ need not be $\Leb^1$-negligible, but $\varphi(Z_2)$ is {\cite[Lem.\ 3.13]{leoni2017}}. Therefore, the set
\begin{align*}
    N:=D\cup\varphi(Z_1\cup Z_2)\cup\{s\in[0,1]:\ \text{\eqref{Eq:causalspeed} fails for }\eta\text{ at }s\}
\end{align*}
is $\Leb^1$-negligible (cf.\ \cref{Th:Causal speed}). 

Fix $s\in[0,1]\setminus N$ and let $t:=\psi(s)$. Then, $\varphi(t)=s$, hence $t\notin Z_1\cup Z_2$. Thus, $\varphi$ is differentiable at $t$ with $\varphi'(t)=e^{w(\gamma_t)}\,\vert\dot\gamma_t\vert/L_w>0$, and $\gamma$ satisfies \eqref{Eq:causalspeed} at $t$. In order to compute the causal speed of $\eta$ at $s$, let $h>0$, and set $k_h:=\psi(s+h)-t$. We have $k_h>0$, since $\psi$ is strictly increasing; $k_h\to0$ as $h\downarrow0$, because $\psi$ is continuous at $s$; and $h=\varphi(t+k_h)-\varphi(t)$. Bringing all these observations together,
  \begin{align*}
      \vert\dot\eta_s\vert&=\lim_{h\downarrow0}\frac{l(\eta_s,\eta_{s+h})}{h}\\
      &=\lim_{h\downarrow 0}\frac{l(\eta_s,\eta_{s+h})}{k_h}\,\frac{k_h}{h}\\
      &=\lim_{h\downarrow0}\frac{l(\gamma_t,\gamma_{t+k_h})}{k_h}\,\frac{k_h}{\varphi(t+k_h)-\varphi(t)}\\
&=\vert\dot\gamma_t\vert\,\frac{1}{\varphi'(t)}=\vert\dot\gamma_t\vert\,\frac{L_w}{\rme^{w(\gamma_t)}\,\vert\dot\gamma_t\vert}=L_w\,\rme^{-w(\eta_s)}.
  \end{align*}

  Therefore, it follows immediately that the following chain of inequalities holds:
  \begin{align*}
      A(\gamma)\leq B(\gamma)=B(\eta)=A(\eta).
  \end{align*}

In the case where $\psi(1)=1$, $\eta\in\LCC_{x,y}([0,1];\mms)$ is a better competitor for the supremum in $\rme^w\odot_q l(x,y)$. If $c:=\psi(1)<1$, we can build an admissible curve from $\eta$ whose $A$-value approximates $B(\gamma)$. Let $\delta\in(0,1)$, and define
\begin{align*}
        \eta^{\delta}_s := \begin{cases}
        \displaystyle\eta_{s/(1-\delta)} & \textnormal{if } s\in[0,1-\delta],\\
        \displaystyle\gamma_{c+(1-c)(s-1+\delta)/\delta} & \textnormal{otherwise}.
    \end{cases}
\end{align*}

It holds that $\eta^{\delta}\in\LCC_{x,y}([0,1];\mms)$. Furthermore, \eqref{Eq:causalspeed} holds for a.e.\ $s\in(0,1-\delta)$, and yields
\begin{align*}
    \vert\dot\eta^{\delta}_s\vert=\lim_{h\downarrow0}\frac{l(\eta^{\delta}_s,\eta^{\delta}_{s+h})}{h}=\frac{\vert\dot\eta_{s/(1-\delta)}\vert}{1-\delta},
\end{align*}
which in turn yields $\rme^{w(\eta^{\delta}_s)}\,\vert\dot\eta^{\delta}_s\vert=\frac{L_w}{1-\delta}$. On the other hand, $\vert\dot\eta^{\delta}_s\vert=0$ for a.e.\ $s\in(1-\delta,1)$. Therefore,
\begin{align*}
    B(\eta^{\delta})=B(\eta)\text{ and }A(\eta^{\delta})=(1-\delta)^{\frac{1-q}{q}}\,A(\eta)=(1-\delta)^{\frac{1-q}{q}}\,B(\eta).
\end{align*}

Since $\eta^{\delta}$ is a competitor for the definition of $\smash{\rme^w\odot_q l}$, it holds that
\begin{align*}
    B(\gamma)=(1-\delta)^{-\frac{1-q}{q}}\,A(\eta^{\delta})\leq (1-\delta)^{-\frac{1-q}{q}}\,\rme^w\odot_q l(x,y).
\end{align*}

Letting $\delta\downarrow0$, $B(\gamma)\leq\rme^w\odot_q l(x,y)$. In case $L_w<\infty$ for all $\gamma\in\LCC_{x,y}([0,1];\mms)$, taking the supremum over all such curves yields
  \begin{align*}
      \rme^w\odot_1 l(x,y) \leq\rme^w\odot_q l(x,y),
  \end{align*}
  as desired.

  \textbf{Case 2: $L_w=+\infty$}. Consider now the case where $L_w=+\infty$. We claim that $\rme^w\odot_q l(x,y)=+\infty$, which gives the desired result. For $n\in\N$, let
  \begin{align*}
      C_n&:=\int_{[0,1]}\min\{\rme^{w(\gamma_r)}\,\vert\dot\gamma_r\vert,n\}\,\d r\in(0,\infty),\\ \varphi_n(t)&:=\frac{1}{C_n}\int_0^t \min\{\rme^{w(\gamma_r)}\,\vert\dot\gamma_r\vert,n\}\,\d r.
  \end{align*}

  Note that $\min\{\rme^{w(\gamma)}\,\vert\dot\gamma\vert,n\}$ vanishes precisely where $\vert\dot\gamma\vert$ does. Hence, the construction above carries over verbatim to construct the left-continuous generalized inverse $\psi_n$, which yields the left-continuous causal curve $\eta^n:=\gamma\circ\psi_n$. In a full $\Leb^1$-measure set, its causal speed satisfies the relation
  \begin{align*}
      \rme^{w(\eta^n_s)}\,\vert\dot\eta^n_s\vert=C_n\frac{\rme^{w(\gamma_t)}\,\vert\dot\gamma_t\vert}{\min\{\rme^{w(\gamma_t)}\,\vert\dot\gamma_t\vert,n\}}\geq C_n,
  \end{align*}
  thus $A(\eta^n)\geq C_n$. Similarly as above, if $\psi_n(1)<1$, we build the admissible curve $\eta^{n,\delta}$ for $\delta\in(0,1)$, which satisfies $A(\eta^{n,\delta})\geq(1-\delta)^{\frac{1-q}{q}}\,C_n$. By monotone convergence, $C_n\to\infty$, which yields $\rme^w\odot_q l(x,y)=+\infty$, as desired.

  Finally, let us consider the case for $l(x,y)=+\infty$. In this situation, we cannot apply directly \cref{Th:Causal speed}, as the time separation between the endpoints is not finite. To apply the result, we split the interval $(0,1)$ as follows:
  \begin{align*}
      G:=\{t\in(0,1):\ l(\gamma_{t-\varepsilon},\gamma_{t+\varepsilon})<+\infty\text{ for some }\varepsilon>0\},\quad K:=(0,1)\setminus G.
  \end{align*}

  By {\cite[Cor.\ 2.24]{beran-braun-calisti-gigli-mccann-ohanyan-rott-samann+-}}, $G$ is open, \eqref{Eq:causalspeed} holds for a.e.\ $t\in G$, and we may adopt the convention that $\vert\dot\gamma_t\vert=+\infty$ for $t\in K$. 
  
  If $\Leb^1(K)>0$, then it follows that $A(\gamma)=+\infty$, thus $\rme^w\odot_q l(x,y)=+\infty$, which yields the result. 
  
  Assume $\Leb^1(K)=0$. Then, the integrals defining $B(\gamma)$ and $A(\gamma)$ can be taken only over the open set $G$. Our strategy now is to partition the set $G$ into small subintervals which yield points on $\gamma$ with finite time separation, where we can reproduce the analysis done above. To this aim, note that $G$ can be written as a countable disjoint union of open intervals $(\alpha_j,\beta_j)$, $j\in\N$, since it is open. Fix $m\in\N$ and consider the finite union of compact intervals $[\alpha_j+1/m,\beta_j-1/m]$, $j\leq m$, denoted by $G_m$. With this construction, $G_m\uparrow G$ as $m\to\infty$.

  Let $[c,d]$ be one of these compact intervals forming $G_m$, and consider the open cover given by $\{(t-\varepsilon_t,t+\varepsilon_t)\}_{t\in[c,d]}$, where $\varepsilon_t>0$ is taken so that $l(\gamma_{t-\varepsilon_t},\gamma_{t+\varepsilon_t})<+\infty$. There exists a finite subcover. From this finite subcover, we build a partition of $[c,d]$ finer that a Lebesgue number of this cover. Using the fact that $l\geq 0$ along $\gamma$ and that it satisfies the reverse triangle inequality, each subinterval has finite time separation between its endpoints. Collecting these subintervals for all the compact
  intervals forming $G_m$ yields a family of non-overlapping intervals $\{[a_i,b_i]\}_{i=1,\dots,N}$ with
  \begin{align*}
      0\leq a_1<b_1\leq a_2<\dots<b_N\leq 1,\quad l(\gamma_{a_i},\gamma_{b_i})<+\infty,\quad \bigcup_{i=1}^N[a_i,b_i]=G_m.
  \end{align*}
  In particular, since the intervals overlap at most at their endpoints,
  \begin{align*}
      \sum_{i=1}^N\int_{[a_i,b_i]}\min\{\rme^{w(\gamma_r)}\,\vert\dot\gamma_r\vert,n\}\,\d r
      =\int_{G_m}\min\{\rme^{w(\gamma_r)}\,\vert\dot\gamma_r\vert,n\}\,\d r.
  \end{align*}

  The strategy to build an appropriate reparametrization of $\gamma$ will be to carry over the above argumentation for each causal $\gamma\vert_{[a_i,b_i]}$, and concatenate the resulting curves. To this end, for $n\in\N$ and $i\in\{1,\dots,N\}$, set
   \begin{align*}
      C_{n,i}&:=\int_{[a_i,b_i]}\min\{\rme^{w(\gamma_r)}\,\vert\dot\gamma_r\vert,n\}\,\d r,\\ \varphi_{n,i}(t)&:=\frac{1}{C_{n,i}}\int_{a_i}^t \min\{\rme^{w(\gamma_r)}\,\vert\dot\gamma_r\vert,n\}\,\d r.
  \end{align*}

  We can assume $C_{n,i}>0$, otherwise the corresponding segment can be dropped from the construction. The construction above carries over verbatim to construct the left-continuous generalized inverses $\psi_{n,i}$. Fix $\delta\in(0,1)$, set $c_{n,i}:=\psi_{n,i}(1)\leq b_i$, and build $\eta^{\delta,n,i}\in\LCC_{\gamma_{a_i},\gamma_{b_i}}([0,1];\mms)$ as above. By the discussion in the case of $l(x,y)<\infty$,
  \begin{align*}
      A(\eta^{\delta,n,i})\geq(1-\delta)^{\frac{1-q}{q}}\,C_{n,i}.
  \end{align*}

  What is left now is to appropriately concatenate these curves, and get an estimate for $B(\gamma)$, which allows to conclude. To this aim, set $b_0:=0$, $a_{N+1}:=1$, $S_n:=\sum_{i=1}^N C_{n,i}$, and $\lambda_{n,i}:=(1-\delta)\,\frac{C_{n,i}}{S_n}$, $i=1,\dots,N$. Next, split the interval $[0,1]$ into consecutive closed intervals $I_0,J_1,I_1,\dots,J_N,I_N$ with $\vert I_i\vert=\delta/(N+1)$ and $\vert J_i\vert=\lambda_{n,i}$. Let $f_i:I_i\to[0,1]$ and $g_i:J_i\to[0,1]$ be the increasing affine bijections, and define
  \begin{align*}
        \eta^{\delta,n}_s := \begin{cases}
        \displaystyle\gamma_{b_i+(a_{i+1}-b_i)f_i(s)} & \textnormal{if } s\in I_i,\\
        \displaystyle\eta^{\delta,n,i}_{g_i(s)} & \textnormal{if }s\in J_i.
    \end{cases}
\end{align*}

By construction, $\eta^{\delta,n}\in\LCC_{x,y}([0,1];\mms)$. Since the time
separation along $\eta^{\delta,n}$ is finite on each $J_i$, for a.e.\ $s\in J_i$, {\cite[Cor.\ 2.24]{beran-braun-calisti-gigli-mccann-ohanyan-rott-samann+-}} gives
\begin{align*}
    \vert\dot\eta^{\delta,n}_s\vert=\frac{\vert\dot\eta^{\delta,n,i}_{g_i(s)}\vert}{\lambda_{n,i}}.
\end{align*}

Finally, bringing everything together, we can estimate
\begin{align*}
    A(\eta^{\delta,n})^q
      &\geq\sum_{i=1}^N\int_{J_i}\rme^{qw(\eta^{\delta,n}_s)}\vert\dot\eta^{\delta,n}_s\vert^q\,\d s\\
      &=\sum_{i=1}^N\lambda_{n,i}^{1-q}\,A(\eta^{\delta,n,i})^q\\
      &\geq(1-\delta)^{1-q}\,\sum_{i=1}^N\lambda_{n,i}^{1-q}\,C_{n,i}^q
      =(1-\delta)^{2(1-q)}\,S_n^q.
\end{align*}

Since $\eta^{\delta,n}$ is a competitor for $\rme^w\odot_q l(x,y)$, this yields
\begin{align*}
    \rme^w\odot_q l(x,y)\geq(1-\delta)^{\frac{2(1-q)}{q}} \,\int_{G_m} \min\{\rme^{w(\gamma_r)}\,\vert\dot\gamma_r\vert,n\}\,\d r.
\end{align*}

Finally, letting $\delta\downarrow0$, $m\to\infty$ and then $n\to\infty$, monotone convergence yields $\rme^w\odot_q l(x,y)\geq B(\gamma)$, and taking the supremum over all $\gamma\in\LCC_{x,y}([0,1];\mms)$ concludes the proof.  
\end{proof}

\begin{corollary}[Intrinsicness]\label{cor:intrinsicness}
 Let $q\in(0,1)$. The metric spacetime $(\mms,\bdtau,l)$ is $q$-intrinsic if and only if it is $1$-intrinsic.
\end{corollary}
\begin{proof}
    For any $q'\in(0,1]$, $(\mms,\bdtau,l)$ is $q'$-intrinsic if and only if $l=\rme^0\odot_{q'}l$. Thus, the claim follows from \cref{Pr:indexp}.
\end{proof}

\begin{remark}[Notation]
  In view of \cref{cor:intrinsicness}, we henceforth drop the prefix "$q$-" and simply speak of intrinsic metric spacetimes.
\end{remark}

The next basic property justifies the terminology from  \cref{Def:Conformal trafo}.

\begin{proposition}[Reverse triangle inequality]\label{Pr:Reverse} Given any continuous $w\colon\mms\to\R$, the function $\smash{\rme^w\odot l}$ satisfies the reverse triangle inequality, i.e. for every $x,y,z\in\mms$,
\begin{align*}
\rme^w\odot l(x,z) \geq \rme^w\odot l(x,y) + \rme^w\odot l(y,z).
\end{align*}
\end{proposition}

\begin{proof} It suffices to address the case when both summands on the right-hand side are nonnegative. The inequality is also clear if the left-hand side is infinite.

In case both summands on the right-hand side are 0, the result follows by non-emptiness of $\LCC_{x,z}([0,1];\mms)$, Indeed, there exist $\alpha\in\LCC_{x,y}([0,1];\mms)$ and $\beta\in\LCC_{y,z}([0,1];\mms)$, and for any $\lambda\in(0,1)$, $\alpha\cup_{\lambda}\beta\in\LCC_{x,z}([0,1];\mms)$.

Assume $\smash{\rme^w\odot l(x,y) = 0}$ and $\smash{\rme^w\odot l(y,z) > 0}$. Given any $\beta\in\LCC_{y,z}([0,1];\mms)$, the curve $\gamma\colon[0,1]\to\mms$ defined by $\gamma_0 := x$ and $\gamma_t := \beta_t$ for every $t\in (0,1]$ clearly belongs to $\LCC_{x,z}([0,1];\mms)$. This implies
\begin{align*}
    \rme^w\odot l(x,z)  \geq \int_{[0,1]}\rme^{w(\gamma_t)}\,\big\vert\dot\gamma_t\big\vert\d t= \int_{[0,1]}\rme^{w(\beta_r)}\,\big\vert\dot\beta_r\big\vert\d r.
\end{align*}
The arbitrariness of $\beta$ implies
\begin{align*}%\label{Eq:Tri}
    \rme^w\odot l(x,z)\geq \rme^w\odot l(y,z) =\rme^w\odot l(x,y) + \rme^w \odot l(y,z).
\end{align*}

Next, assume $\smash{\rme^w\odot l(x,y) > 0}$ and $\smash{\rme^w\odot l(y,z) = 0}$. In this case, given any $\alpha\in \LCC_{x,y}([0,1];\mms)$, set $\varepsilon\in(0,1)$, and define $\gamma\in\smash{\LCC_{x,z}([0,1];\mms)}$ by $\gamma:=\alpha\,\cup _{1-\varepsilon}\beta$, where $\beta$ is the constant curve in $z$. Then,
\begin{equation*}
    \begin{aligned}
           \rme^w\odot l(x,z) &\geq \int_{[0,1]}\rme^{w(\gamma_t)}\,\big\vert\dot\gamma_t\big\vert\d t=\int_{[0,1]}\rme^{w(\alpha_r)}\,\big\vert\dot\alpha_r\big\vert\d r,
    \end{aligned}
\end{equation*}
and the reverse triangle inequality follows by the arbitrariness of $\alpha$.

By the previous discussions, we may and will thus assume now that $\smash{\rme^w\odot l(x,z)}$ is finite and  $\smash{\rme^w\odot l(x,y)}$ and $\smash{\rme^w\odot l(y,z)}$ are positive. Arguing as in the previous two paragraphs shows that $\smash{\rme^w\odot l(x,y)}$ and $\smash{\rme^w\odot l(y,z)}$ are finite. Therefore, let $\smash{(\alpha^n)_{n\in\N}}$ and $\smash{(\beta^n)_{n\in\N}}$ be two maximizing sequences in $\smash{\LCC_{x,y}([0,1];\mms)}$ and $\smash{\LCC_{y,z}([0,1];\mms)}$ for the definitions of $\smash{\rme^w\odot l(x,y)}$ and $\smash{\rme^w\odot l(y,z)}$, respectively. By the previous considerations, the assignments
\begin{align*}
    a_n &:= \int_{[0,1]} \rme^{w(\alpha_r^n)}\,\big\vert\dot\alpha_r^n\big\vert\d r,\\
    b_n &:= \int_{[0,1]} \rme^{w(\beta_r^n)}\,\big\vert\dot\beta_r^n\big\vert\d r
\end{align*}
define bounded sequences $(a_n)_{n\in\N}$ and $(b_n)_{n\in\N}$ which may and will also be taken to be positive without loss of generality; we also abbreviate their limits by
\begin{align*}
    a &:= \rme^w\odot l(x,y),\\
    b &:=\rme^w\odot l(y,z).
\end{align*}
Consider the sequence $(\lambda_n)_{n\in\N}$ in $(0,1)$ defined by $\smash{\lambda_n := (a_n+b_n)^{-1}\,a_n}$. Given any $n\in\N$, let $\smash{\gamma^n\in\LCC_{x,z}([0,1];\mms)}$  denote the concatenation $\smash{\alpha^n\cup_{\lambda_n}\beta^n}$ from \cref{Re:Beh conc}. By construction, we obtain
\begin{align*}
\rme^w\odot l(x,z) &\geq \liminf_{n\to\infty} \int_{[0,1]} \rme^{w(\gamma_t^n)}\,\big\vert\dot\gamma_t^n\big\vert\d t\\
&= \liminf_{n\to\infty} \int_{[0,1]}\rme^{w(\alpha^n_r)}\, \big\vert\dot\alpha_r^n\big\vert\d r\\
&\qquad\qquad+ \int_{[0,1]}\rme^{w(\beta^n_r)}\, \big\vert\dot\beta_r^n\big\vert\d r \\
&= a+b\\
&= \rme^w\odot l(x,y)+ \rme^w\odot l(y,z).
\end{align*}
This terminates the proof.
\end{proof}

\begin{remark}[On negative exponents $q\in(-\infty,0)$]
    In Definition \ref{Def:Conformal trafo}, one could \textit{a priori} work with negative exponents as well, namely $q\in(-\infty,1]\setminus\{0\}$ (cf.\ Beran et al.\ \cite{beran-braun-calisti-gigli-mccann-ohanyan-rott-samann+-}). However, it is easily seen that a conformal time separation function as defined above with $q<0$ fails to satisfy the reverse triangle inequality.

    Indeed, consider the metric spacetime $(\mms,\bdtau,l)$ built as follows. Let $\R^{1,1}$ be the 2-dimensional Minkowski space, and let $\lambda$ be a future directed null curve connecting two distinct points $x$ and $y$. Let $\mms:=J^-(x)\cup J^+(y)\cup\operatorname{im}\lambda$. Define $l$ as the supremum over all lengths of causal curves between two points, and if there are no such curves, set $l:=-\infty$. This is known as a \emph{causal funnel} (cf.\ Kunzinger--Sämann \cite{kunzinger-samann2018}*{Ex.\ 3.19}). Note that, by construction, for all $\gamma\in\LCC([0,1];\mms)$ such that $\gamma([0,1])\subset\operatorname{im}\lambda$, it holds that $\vert\dot{\gamma}\vert=0$ $\Leb^1$-a.e.

    Let $z\in I^-(x)$. It is easily seen that every $\gamma\in\LCC_{z,y}([0,1];\mms)$ has a segment which satisfies the property from the previous paragraph, using that $\gamma$ must be left-continuous at $y$. Therefore, choosing any $w\in\CC(\mms)$ and $q<0$, this leads, by our infinity conventions, to $\smash{\rme^w\odot_q l}(z,y)=0$. In the same way, $\smash{\rme^w\odot_q l}(x,y)=0$. On the other hand, one can easily check that $\smash{\rme^w\odot_q l}(z,x)>0$. Hence, $0=\smash{\rme^w\odot_q l}(z,y)<\smash{\rme^w\odot_q l}(z,x)+\smash{\rme^w\odot_q l}(x,y)$, and the reverse triangle inequality does not hold.
    
    Moreover, a similar pathology would occur in a backward spacetime, where the same example holds choosing instead $z\in I^+(y)$, which would lead to a similar contradiction for right-continuous causal curves.
\end{remark}

\subsection{Chronology and causality} Our next step is to  compare the relations of chronology and causality induced by the given $l$ and  general conformal time separation functions according to \cref{Def:Conformal trafo}. We also discuss the dependence on the $\log$-conformal factor.

Given any $w\in \Cont(\mms)$, let $\smash{\ll^w}$ and $\smash{\leq^w}$ be the chronology and causality induced by $\smash{\rme^w\odot l}$, respectively.

\begin{proposition}[Causality]\label{Pr: causality} For every $w\in\Cont(\mms)$ the causality  relations $\leq$ and $\smash{\leq^w}$ coincide. In particular, the relation $\smash{\leq^w}$ does not depend on the choice of $w$.
\end{proposition}

\begin{proof} If given points $x,y\in\mms$ are in either causal relation, it suffices to observe nonemptiness of $\smash{\LCC_{x,y}([0,1];\mms)}$.
\end{proof}

\begin{proposition}[Chronology]\label{Le:Caus} Given any $w,w'\in \Cont(\mms)$, the following statements hold.
\begin{enumerate}[label=\textnormal{\textcolor{black}{(}\roman*\textcolor{black}{)}}]
\item The relation $\smash{\ll^w}$ is contained in $\ll$.
\item The relations $\smash{\ll^w}$ and $\smash{\ll^{w'}}$ coincide. In particular, the relation $\smash{\ll^w}$ does not depend on the choice of $w$. Moreover, if $l$ is intrinsic, then the relations $\ll$ and $\smash{\ll^w}$ coincide.
\end{enumerate}
\end{proposition}

\begin{proof} Assume that $\smash{x,y\in\mms}$ obey $\smash{\rme^w\odot l(x,y)>0}$. This implies the existence of a path $\smash{\gamma\in\LCC_{x,y}([0,1];\mms)}$ such that
\begin{align}\label{Eq:>0}
\int_{[0,1]}\rme^{w(\gamma_r)}\,\big\vert\dot\gamma_r\big\vert\d r>0.
\end{align}
This implies $\{\vert\dot\gamma\vert > 0\}$ has positive $\Leb^1$-measure. By \cref{Th:Causal speed},
\begin{align*}%\label{Eq:>>0}
0 < \int_{[0,1]} \big\vert\dot\gamma_r\big\vert\d r \leq l(x,y).
\end{align*}

To prove the second claim, we start again from \eqref{Eq:>0}. There is a continuity point $t\in (0,1]$ of $w\circ\gamma$ and $w'\circ\gamma$ such that for every $s\in (0,t)$, the $\Leb^1$-measure of $\{\vert\dot\gamma\vert > 0\}\cap[s,t]$ is positive. (Otherwise cover $[1-\delta,1]$, where $\delta>0$ is chosen such that \eqref{Eq:>0} holds for $[1-\delta,1]$ instead of $[0,1]$, with finitely many relatively open intervals on which $\vert\dot\gamma\vert = 0$ $\Leb^1$-a.e.\ and derive a contradiction.) Since $t$ is a continuity point for $w' \circ\gamma$, there exists $s \in (0,t)$ such that $w'(\gamma_t) \leq w'(\gamma_r)+1$ for every $r\in [s,t]$. This implies
\begin{align*}
0 < \rme^{w'(\gamma_t)-1}\,\int_{[s,t]} \big\vert\dot\gamma_r\big\vert\d r \leq \int_{[s,t]}\rme^{w'(\gamma_r)}\,\big\vert\dot\gamma_r\big\vert \d r \leq \rme^{w'}\odot l(x,y).
\end{align*}
The reverse inclusion is shown by swapping the roles of the $\log$-conformal factors.

The last claim follows by noting that, if $l$ is intrinsic, $l=\rme^0\odot l$.
\end{proof}

The following example shows that these statements are the best possible.

\begin{example}[Sharpness]\label{ex: sharpness} The chronological relation $\ll$ need not be contained in $\smash{\ll^w}$ for any $w\in \Cont(\mms)$. Indeed, consider the two-point metric spacetime $(\mms,\bdtau,l)$ with $\mms := \{0,1\}$, $\bdtau$ the discrete topology, and time separation function $l\colon\mms^2 \to \R_+\cup\{-\infty\}$ defined through $l(0,0) := l(1,1) := 0$, $l(0,1) := 1$, and $l(1,0) := -\infty$. Then every $\gamma\in \LCC([0,1];\mms)$  jumps at most once, which gives $\vert\dot\gamma\vert= 0$ $\Leb^1\mres[0,1]$-a.e. Since $l(0,1)>0$, this shows $l$ is not intrinsic. Moreover, clearly $0 \ll 1$ yet $0 \not\ll^w 1$ for any $w\in \Cont(\mms)$.
\end{example}

\subsection{Semicontinuity}

We study now the preservation of semicontinuity of the time separation function under conformal transformations. We find that lower semicontinuity is preserved under weaker assumptions, whereas upper semicontinuity requires of stronger properties of the original spacetime.

\begin{proposition}[Lower semicontinuity]\label{Pr: LSC} Suppose $l_+$ is lower semicontinuous. Then,  the positive part $\smash{(\rme^w\odot l)_+}$ is lower semicontinuous, i.e.~for every $x,y\in\mms$ and all sequences $(x_n)_{n\in\N}$ and $(y_n)_{n\in\N}$ in $\mms$ converging to $x,y\in\mms$, respectively,
\begin{align*}
(\rme^w\odot l)_+(x,y) \leq \liminf_{n\to\infty}(\rme^w \odot l)_+(x_n,y_n).
\end{align*}
\end{proposition}

\begin{proof} Without loss of generality, we may and will assume $\smash{\rme^w\odot l(x,y)}$ is positive. Let $\smash{\gamma\in\LCC_{x,y}([0,1];\mms)}$ be such that
\begin{align}\label{Eq:THX}
    \int_{[0,1]} \rme^{w(\gamma_r)}\,\big\vert\dot\gamma_r\big\vert\d r >0.
\end{align}
We define $s^*,t^*\in[0,1]$ by
\begin{align}\label{Eq:st}
\begin{split}
    s^* &:= \sup\{s \in [0,1] : \vert\dot\gamma\vert\textnormal{ vanishes } \Leb^1\mres[0,s]\textnormal{-a.e.}\},\\
    t^* &:= \inf\{t \in [0,1] : \vert\dot\gamma\vert\textnormal{ vanishes } \Leb^1\mres[t,1]\textnormal{-a.e.}\}.
\end{split}
\end{align}
By \eqref{Eq:THX}, we have $s^*<t^*$. By Levi's monotone convergence theorem,
\begin{align}\label{Eq:Irrespq}
\begin{split}
    \int_{[0,1]} \rme^{w(\gamma_r)}\,\big\vert\dot\gamma_r\big\vert\d r&=\int_{[s^*,t^*]} \rme^{w(\gamma_r)}\,\big\vert\dot\gamma_r\big\vert\d r\\
    &= \lim_{\delta\to 0^+}\int_{[s^*+\delta,t^*-\delta]} \rme^{w(\gamma_r)}\,\big\vert\dot\gamma_r\big\vert\d r.
\end{split}
\end{align}

Let $\delta\in (0,(t^*-s^*)/2)$ be fixed. By definition \eqref{Eq:st} of $s^*$ and $t^*$, the set $\{\vert\dot\gamma\vert > 0\}$ has positive measure with respect to $\smash{\Leb^1\mres [0,s^*+\delta]}$ and $\smash{\Leb^1\mres [t^*-\delta,1]}$. By \eqref{Eq:JensenIneq}, we thus get $x\ll \gamma_{s^*+\delta}$ and $\gamma_{t^*-\delta}\ll y$ and consequently $\smash{x_n \ll\gamma_{s^*+\delta}}$ and $\smash{\gamma_{t^*-\delta} \ll y_n}$ for every sufficiently large $n\in\N$ by the hypothesized lower semicontinuity of the function $l_+$. Given such $n$,  $\smash{\LCC_{x_n,\gamma_{s^*+\delta}}([0,s^*+\delta];\mms)}$ and $\smash{\LCC_{\gamma_{t^*-\delta},y_n}([t^*-\delta,1];\mms)}$ are thus nonempty. Hence, let us fix any elements $\smash{\alpha^n\in\LCC_{x_n,\gamma_{s^*+\delta}}([0,s^*+\delta];\mms)}$ and $\smash{\beta^n\in\LCC_{\gamma_{t^*-\delta},y_n}([t^*-\delta,1];\mms)}$. Moreover, let $\smash{\sigma^n\in\LCC_{x_n,y_n}([0,1];\mms)}$ be the concatenation (without reparametrization) of $\smash{\alpha^n}$, the restriction $\smash{\gamma\big\vert_{[s^*+\delta,t^*-\delta]}}$, and $\smash{\beta^n}$ according to \cref{Re:Beh conc}. Then we obtain
\begin{align*}
    \int_{[s^*+\delta,t^*-\delta]} \rme^{w(\gamma_r)}\,\big\vert\dot\gamma_r\big\vert\d r
    &\leq  \liminf_{n\to\infty} \int_{[0,1]} \rme^{w(\sigma_r^n)}\,\big\vert\dot\sigma_r^n\big\vert\d r\\
    &\leq \liminf_{n\to\infty} \rme^w\odot l(x_n,y_n).
\end{align*}
Combined with \eqref{Eq:Irrespq} and \eqref{Eq:THX}, the arbitrariness of $\delta$ and $\gamma$ terminate the proof.
\end{proof}

The following lemma will be used several times in the subsequent discussion. In its formulation and henceforth, we call a function $v$ defined on a real interval a \emph{step function} if it assumes only finitely many values, and each of the preimages is a finite union of intervals. We omit the elementary proof of \cref{Le:Step}.

\begin{lemma}[Simple approximation of left-continuous functions]\label{Le:Step} Let $f$ be a left-continuous function and $g\in L^1([0,1])$. Assume that $f$ is bounded from above in $[0,1]$ and that $fg\in L^1([0,1])$. Then for every compact subinterval $I$ of $(0,1]$ such that $\inf I$ is a continuity point of $f$ and every $\varepsilon >0$, there exists a step function $v$ on $I$ such that $v\geq f$ and $\int_I\vert fg-vg\vert \leq \varepsilon$.
\end{lemma}

\begin{proposition}[Upper semicontinuity]\label{Pr:USC} Suppose $l$ is upper semicontinuous and $\smash{l_+}$ is finite. Assume the metric spacetime $(\mms,\bdtau,l)$ has limit curves. Let $w$ be bounded from above on every causal emerald in $\mms$. Then $\smash{\rme^w\odot l}$ is upper semicontinuous, i.e.~for every $x,y\in\mms$ and all sequences $(x_n)_{n\in\N}$ and $(y_n)_{n\in\N}$ in $\mms$ converging to $x,y\in\mms$, respectively,
\begin{align*}
\rme^w\odot l(x,y) \geq\limsup_{n\to\infty} \rme^w\odot l(x_n,y_n).
\end{align*}
\end{proposition}

\begin{proof} If $w$ vanishes identically, the claim follows from \cite{beran-braun-calisti-gigli-mccann-ohanyan-rott-samann+-}*{Lem.~2.38} (and will be used below). Note $\smash{\rme^0\odot l}$ does not necessarily coincide with $l$.

For the rest of the proof, we fix $q\in(0,1)$, in order to later use a H\"older-type inequality, and show the result for $\smash{\rme^w\odot_q l(x,y)}$ (cf.\ \cref{Rem:exponent} and \cref{Pr:indexp}). 

For general $w$, it suffices to consider the limit superior being nonnegative. Up to a non\-relabeled subsequence, this gives  nonemptiness of  $\smash{\LCC_{x_n,y_n}([0,1];\mms)}$ for every $n\in\N$. We thus obtain $x_n \leq y_n$ for every $n\in\N$, which combines with upper semicontinuity of $l$ to yield $x\leq y$. This entails nonemptiness of $\smash{\LCC_{x,y}([0,1];\mms)}$. Consequently, we deduce  nonnegativity of $\smash{\rme^w\odot_q l(x,y)}$. In the case where the limit superior is zero, we are done. Thus, we will henceforth assume it is positive. Moreover, in the case where $\smash{\rme^w\odot_q l(x,y)}=+\infty$, we are done. Therefore, we will assume it is finite. Let $C$ denote a constant bounding  $w$ from above on the causal emerald spanned by the compact closures of $\{x\}\cup\{x_n : n\in\N\}$ and $\{y\}\cup\{y_n: n\in\N\}$.

For later use, we  prepare some preliminary material.

First, we claim up to a nonrelabeled subsequence we have
\begin{align}\label{Eq:supfinite}
\sup_{n\in\N} l(x_n,y_n) \vee \sup_{n\in\N} \rme^w\odot_ql(x_n,y_n) &< \infty. 
\end{align}
Indeed, by \cref{Th:Causal speed} and upper semicontinuity  of $l$,
\begin{align}\label{Eq:eC}
\limsup_{n\to\infty} \rme^w\odot_q l(x_n,y_n) &\leq \rme^C \limsup_{n\to\infty} l(x_n,y_n) \leq\rme^C\,l(x,y).
\end{align}
The right-hand side is finite by our assumption on $l$, and so are the two involved limits superior. This shows the claim.

Second, the relation \eqref{Eq:supfinite} implies there exists a sequence $\smash{(\gamma^n)_{n\in\N}}$ of elements $\gamma^n\in\LCC_{x_n,y_n}([0,1];\mms)$ which are $2^{-n}$-almost optimal for $\smash{\rme^w\odot_q l(x_n,y_n)}$. This sequence is fixed from now. 

Third, as $(\mms,\bdtau,l)$ has limit curves, $(\gamma^n)_{n\in\N}$ has a limit $\gamma\in\LCC([0,1];\mms)$ with respect to $\sfD$ along a nonrelabeled subsequence. Moreover, up to a further nonre\-labeled subsequence, we may and will assume  $\smash{(\gamma^n)_{n\in\N}}$ converges to $\gamma_r$ pointwise $\Leb^1$-a.e.

Let $\varepsilon > 0$ be fixed from now on.
Let $s\in[0,1)$ be a continuity point of $w\circ\gamma$, and fix $t\in(s,1]$. Since both $l_+$ and $\smash{\rme^w\odot_q l(x,y)}$ are finite, \eqref{Eq:JensenIneq} allows to use \cref{Le:Step} obtain a step function $v$ on $[s,t]$ such that $v\geq w\circ\gamma$ and $\int_{[s,t]}\big\vert\rme^{qw(\gamma_r)}\,\vert\dot\gamma_r\vert^q-\rme^{qv(r)}\,\vert\dot\gamma_r\vert^q\big\vert\,\d r\leq\varepsilon$.

The reverse triangle inequality from \cref{Pr:Reverse} and  the simple inclusion $\smash{\Restr_s^t\circ\gamma\in \LCC_{\gamma_s,\gamma_t}([0,1];\mms)}$ give
\begin{align}\label{Eq:Comb1}
\rme^w\odot_ql(x,y) &\geq \rme^w\odot_q l(\gamma_s,\gamma_t) \geq \Big[\!\int_{[s,t]} \rme^{qw(\gamma_r)}\,\big\vert\dot\gamma_r\big\vert^q\d r\Big]^{1/q}.
\end{align}
Using the construction of $v$, we estimate
\begin{align*}%\label{Eq: Comb3}
\Big[\!\int_{[s,t]} \rme^{qw(\gamma_r)}\,\big\vert\dot\gamma_r\big\vert^q\d r\Big]^{1/q}\geq \Big[\!\int_{[s,t]}\rme^{qv(r)}\,\big\vert\dot\gamma_r\big\vert^q\d r-\varepsilon\Big]^{1/q}.
\end{align*}

By \eqref{Eq:supfinite} combined with upper semicontinuity and the reverse triangle inequality for $l$, the result \cite{beran-braun-calisti-gigli-mccann-ohanyan-rott-samann+-}*{Lem.~2.38} quoted in the first paragraph of this proof applies to any of the finitely many maximal  intervals where $v$ is constant. (Technically, this argument requires the convergence of $\smash{(\gamma_r^n)_{n\in\N}}$ to $\gamma_r$ at every left endpoint $r$ of any maximal  interval $I$ on which $v$  is constant. However, this further property is easy to achieve ad hoc  in the construction of $v$ in \cref{Le:Step} using the pointwise $\smash{\Leb^1}$-a.e.~convergence of $\smash{(\gamma^n)_{n\in\N}}$ to $\gamma$.) This yields
\begin{align*}%\label{Eq:Comb4}
\Big[\!\int_{[s,t]} \rme^{qv(r)}\,\big\vert\dot\gamma_r\big\vert^q\d r\Big]^{1/q} &\geq \limsup_{n\to\infty} \Big[\!\int_{[s,t]}\,\rme^{qv(r)}\,\big\vert\dot\gamma_r^n\big\vert^q\d r\Big]^{1/q}\\ &\geq \limsup_{n\to\infty}\Big[\!\int_{[s,t]}\rme^{qw(\gamma_r)}\,\big\vert\dot\gamma_r^n\big\vert^q\d r\Big]^{1/q},
\end{align*}
where the first inequality is a consequence of the dominated convergence theorem, since the properties that $w\circ\gamma$ is continuous at co-countably many points and bounded from above by $C$ are inherited by $v$.

Egorov's theorem implies $\smash{(w\circ\gamma^n)_{n\in\N}}$ converges uniformly to $w\circ\gamma$ up to a set of arbitrarily small $\Leb^1$-measure. More precisely, given $\delta>0$, there exists an $\Leb^1$-measurable subset $F$ of $[0,1]$ with $\smash{\Leb^1[F] \leq \delta/2}$ such that for every  sufficiently large $n\in\N$, we have $\vert w\circ \gamma_r - w\circ\gamma_r^n\vert \leq \varepsilon$ on $[0,1]\setminus F$.

We claim the sequence  $(\rme^{qw\circ\gamma^n}\,\vert\dot\gamma^n\vert^q)_{n\in\N}$ is uniformly integrable. That is, given any $\varepsilon>0$ there exists $\delta\in (0,1/2)$  such that whenever $E$ is an $\Leb^1$-measurable subset of $[0,1]$ with $\Leb^1[E]\leq \delta$, then 
\begin{align}\label{Eq:UNIFINT}
\sup_{n\in\N}\int_{E} \rme^{qw(\gamma_r^n)}\,\big\vert\dot\gamma_r^n\big\vert^q\d r \leq \varepsilon.
\end{align} 
Indeed, fix a number $q'\in (q,1)$ and set $p:= q'/q$. Since
\begin{align*}
\sup_{n\in\N} \int_{[0,1]} \rme^{q'\,w(\gamma_r^n)}\,\big\vert\dot\gamma_r^n\big\vert^{q'}\d r \leq \rme^{q'C}\sup_{n\in\N}\int_{[0,1]} \big\vert\dot\gamma_r^n\big\vert^{q'}\d r \leq \rme^{q'C}\sup_{n\in\N} l(x_n,y_n)^{q'},
\end{align*}
by \eqref{Eq:supfinite} the sequence in question is uniformly $L^p$-bounded. This gives the claim by a straightforward application of Hölder's inequality. 

\iffalse

and let $\varepsilon > 0$. Given $\delta \in (0,1/2)$ to be determined later, let $E$ be an $\Leb^1$-measurable subset of $[0,1]$ with $\Leb^1[E] \leq \delta$. Set $p := q'/q$ and let $p'$ denote the dual exponent of $p$. Then Hölder's inequality and \cref{Th:Causal speed} imply
\begin{align*}
\sup_{n\in\N} \int_E \rme^{qw(\gamma_r^n)}\,\big\vert\dot\gamma_r^n\big\vert^q\d r &\leq \rme^{qC}\sup_{n\in\N} \int_E \big\vert\dot\gamma_r^n\big\vert^q\d r\\
&\leq \rme^{qC}\,\Leb^1[E]^{1/p'} \sup_{n\in\N} \Big[\!\int_0^1 \big\vert\dot\gamma_r^n\big\vert^{q'}\d r\Big]^{1/p}\\
&\leq \rme^{qC}\,\delta^{1/r'}\sup_{n\in\N} l(x_n,y_n)^q.
\end{align*}
Since the last supremum is finite by \eqref{Eq:supfinite}, it is now easy to choose $\delta$ in such a way that the right-hand side becomes no larger than $\varepsilon$.

\fi

\iffalse
For later use, we claim the sequence $(\vert\dot\gamma^n\vert^q)_{n\in\N}$ is uniformly integrable. This is where $q'$-intrinsicness of  $l$ comes into play. Indeed,
\begin{align*}
\limsup_{R\to\infty}\sup_{n\in\N} \int_{\{\vert \dot\gamma^n \vert^q \geq R\}} \vert\dot\gamma^n\vert^q\d \Leb^1 &\leq \limsup_{R\to\infty} R^{1-q'/q} \sup_{n\in\N} \int_{\{\vert\dot\gamma^n\vert^q\geq R\}} \vert \dot\gamma^n\vert^{q'} \d \Leb^1\\
&\leq \limsup_{R\to \infty} R^{1-q'/q} \sup_{n\in\N} \int_{[0,1]} \vert \dot\gamma^n\vert^{q'}\d \Leb^1\\
&\leq \limsup_{R\to\infty} R^{1-q'/q} \sup_{n\in\N} l(x_n,y_n)^{q'}.
\end{align*} 
As $q < q'$ and the last supremum is finite, the right-hand side equals zero.
\fi

Now, let $\delta\in (0,1/2)$ be as in the previous paragraph (where $\varepsilon>0$ is still the one fixed above), and choose $s$, the continuity point of $w\circ\gamma$, to be $s\in (0,\delta/4]$, and fix $t\in  [1-\delta/4,1)$. By construction, the set $[0,1]\setminus [s,t]$ has $\Leb^1$-measure no larger than $\delta/2$.

Applying Egorov's Theorem with this choice of $\delta$ gives
\begin{align*}
\limsup_{n\to\infty} \Big[\!\int_{[s,t]} \rme^{qw(\gamma_r)}\,\big\vert\dot\gamma_r^n\big\vert^q\d r\Big]^{1/q} &\geq \rme^{-\varepsilon} \limsup_{n\to\infty} \Big[\!\int_{[s,t]\setminus F} \rme^{qw(\gamma_r^n)}\,\big\vert\dot\gamma_r^n\big\vert^q\d r\Big]^{1/q}.
\end{align*}
By construction, the complement $E$ of $[s,t] \setminus F$ relative to $[0,1]$ is contained in the union of $[0,s]\cup [t,1]$ with $F$, which has $\Leb^1$-measure no larger than  $\delta$.  The uniform integrability from \eqref{Eq:UNIFINT} leads to
\begin{align}\label{Eq:Comb2}
\begin{split}
\limsup_{n\to\infty} \Big[\!\int_{[s,t]\setminus F}  \rme^{qw(\gamma_r^n)}\,\big\vert\dot\gamma_r^n\big\vert^q\d r\Big]^{1/q} &\geq \limsup_{n\to\infty} \Big[\!\int_{[0,1]}  \rme^{qw(\gamma_r^n)}\,\big\vert\dot\gamma_r^n\big\vert^q\d r - \varepsilon\Big]^{1/q}.
\end{split}
\end{align}
Indeed, by the second paragraph of this proof, the term in the latter  parentheses becomes positive for sufficiently small fixed $\varepsilon$. Combining \eqref{Eq:Comb1} and \eqref{Eq:Comb2} with the arbitariness of $\varepsilon$ terminates the proof.
\end{proof}

\begin{remark}[Dropping finiteness] At the expense of slightly different hypotheses, one can drop the finiteness assumption on $\smash{l_+}$ from \cref{Pr:USC} while retaining its conclusion. Instead of finiteness of $\smash{l_+}$, assume $l$ is  intrinsic according to \cref{Def:intrinsic} and $w$ is bounded from below on every causal diamond in addition to the rest of \cref{Pr:USC}. Its claim holds vacuously if $\smash{\rme^w\odot l(x,y) =\infty}$, hence let us assume its finiteness. Then, since $l$ is intrinsic, \eqref{Eq:eC} is bounded from above by $\smash{\rme^{C-c}\,\rme^w\odot l(x,y)}$, where $c$ denotes a uniform lower bound on $w$ on the causal diamond $J(x,y)$. The rest of the previous proof remains the same.
\end{remark}

\subsection{Conformal invariances of causality theory}
In this section, we collect results describing how the causal structure behaves under conformal transformations. Our first step is to study the relation between the causal speed of any given causal curve when it is computed with both the original and the conformal time separation functions. We obtain that both are related by a factor involving the $\log$-conformal factor. We then establish some immediate results concerning causality theory.

\begin{proposition}[Causal speed under conformal transformation]\label{Pr:Causalspeedchange} Let $(\mms,\bdtau,l)$ be a metric spacetime such that chronological cones form a sub-basis of the topology. Let $w\colon \mms\to\R$ be continuous. Let $\gamma\colon[0,1]\to\mms$ be a causal curve. Finally, let $\smash{\vert\dot\gamma\vert_{w}}$ and $\smash{\vert\dot\gamma\vert}$ denote its causal speed induced by $\smash{\rme^w\odot l}$ and $l$, respectively. Then
\begin{align*}
    \big\vert \dot\gamma\big\vert_{w} = \rme^{w\circ \gamma}\,\big\vert\dot\gamma\big\vert\quad\Leb^1\textnormal{-a.e.}
\end{align*}
\end{proposition}

\begin{proof} Let $t\in (0,1)$ be a continuity point of $\gamma$ which satisfies
\begin{align*}
   \big\vert\dot\gamma_t\big\vert_{w} &= \lim_{h\to 0^+} \frac{\rme^w\odot l(\gamma_{t-h},\gamma_{t+h})}{2h},\\
   \big\vert\dot\gamma_t\big\vert &= \lim_{h\to 0^+}\frac{l(\gamma_{t-h},\gamma_{t+h})}{2h}.
\end{align*}
By \cref{Re:Leftright} and \cref{Th:Causal speed}, $\Leb^1$-a.e.~point obeys these requirements. 

We first prove the inequality ``$\leq$''. As $w$ is continuous and chronological cones form a subbasis of the topology of $\mms$, given any  $\varepsilon > 0$ there are $n,m\in\N_0$ and $x_1,\dots,x_n,y_1,\dots,y_m$ with $w\leq w(\gamma_t) + \varepsilon$ on $U$, where 
\begin{align*}
U := I^+(x_1)\cap \dots \cap I^+(x_n) \cap I^-(y_1)\cap \dots \cap I^-(y_m)    
\end{align*} 
is an open neighborhood of $\gamma_t$. Combining this with the continuity of $\gamma$ at $t$, let us fix $\delta > 0$ be such that for every $h\in [0,\delta]$, we have $\smash{\gamma_{t-h}\in I^+(x_i)}$ for every $i\in\{1,\dots,n\}$ and $\smash{\gamma_{t+h} \in I^-(y_j)}$ for every $j\in\{1,\dots,m\}$. By the push-up property,  this implies that $\smash{J(\gamma_{t-h},\gamma_{t+h}) \subset J^+(\gamma_{t-h}) \subset I^+(x_i)}$ for every $i\in\{1,\dots,n\}$ and $\smash{J(\gamma_{t-h},\gamma_{t+h}) \subset J^-(\gamma_{t+h}) \subset I^-(y_j)}$ for every $j\in\{1,\dots,m\}$. In turn, this entails that $\smash{J(\gamma_{t-h},\gamma_{t+h})\subset U}$ for every $h\in [0,\delta]$. By these considerations, 
   \begin{align*}
       \big\vert \dot\gamma_t\big\vert_{w}&=\lim_{h\to0^+}\frac{\rme^w\odot l(\gamma_{t-h},\gamma_{t+h})}{2h}
       \\&=\lim_{h\to0^+}\frac{1}{2h}\sup\!\Big\lbrace\int_{[0,1]}  \rme^{w(\alpha_r)}\,\big\vert\dot\alpha_r\big\vert\d r : \alpha\in \LCC_{\gamma_{t-h},\gamma_{t+h}}([0,1];\mms)\Big\rbrace\\
       &\leq \rme^{w(\gamma_t)+\varepsilon}\, \liminf_{h\to0^+}\frac{1}{2h}\sup\!\Big\lbrace\int_{[0,1]}  \big\vert\dot\alpha_r\big\vert\d r : \alpha\in \LCC_{\gamma_{t-h},\gamma_{t+h}}([0,1];\mms)\Big\rbrace \\
       &\leq \rme^{w(\gamma_t)+\varepsilon} \lim_{h\to0^+}\frac{l(\gamma_{t-h},\gamma_{t+h})}{2h} \\ & = \rme^{w(\gamma_t)+\varepsilon} \,\big\vert\dot\gamma_t\big\vert.
   \end{align*}
   The arbitrariness of $\varepsilon$ yields the first claim.

   We now show the inequality ``$\geq$''. We adopt the entire setup and notation from the previous paragraph, except that we replace $\varepsilon$ by $1/k$, where $k\in\N$ is fixed, and stipulate $w\geq w(\gamma_t) - 1/k$ on $U$. By the inequality we have already established, we may and will assume $\smash{\vert \dot\gamma_t\vert_{w}}$ is finite and $\vert\dot\gamma_t\vert$ is positive. For  $h\in (0,t)\cap (0,1-t)$, the curve $\smash{\alpha\in \LCC_{\gamma_{t-h},\gamma_{t+h}}([0,1];\mms)}$ given  by $\smash{\alpha_r := \gamma_{(1-r)(t-h) + r(t+h)}}$ is admissible in the definition of $\smash{\rme^w\odot l(\gamma_{t-h},\gamma_{t+h})}$. This yields
   \begin{align}\label{Eq:Last}
   \begin{split}
       \big\vert \dot\gamma_t\big\vert_{w} &= \lim_{h\to 0^+} \frac{\rme^w\odot l(\gamma_{t-h},\gamma_{t+h})}{2h}\\
       &\geq \limsup_{h\to 0^+} \frac{1}{2h}\,\int_{[0,1]}\rme^{qw(\alpha_r)}\,\big\vert\dot\alpha_r\big\vert\d s\\
       &\geq \rme^{w(\gamma_t)-1/k}\,\limsup_{h\to 0^+} \frac{1}{2h}\,\int_{[t-h,t+h]} \big\vert\dot\gamma_s\big\vert\d r.
       \end{split}
   \end{align}
   %It remains to distinguish two cases. 
   
   The previous bounds show $1_E\,\vert\dot\gamma\vert^q$ is locally $\Leb^1$-integrable, where $E := \{\vert\dot\gamma\vert_{w,q} < \infty\}$. Letting $t$ be a Lebesgue point of this function in \eqref{Eq:Last} (and recalling  the left-hand side is finite), we deduce 
   \begin{align*}
       \big\vert\dot\gamma_t\big\vert_{w} \geq \rme^{w(\gamma_t)-1/k}\,\limsup_{h\to 0^+} \Big[\frac{1}{2h}\int_{[t-h,t+h]} 1_E(s)\,\big\vert \dot\gamma_s\big\vert\d s\Big] = \rme^{w(\gamma_t)-1/k}\,\big\vert\dot\gamma_t\big\vert.
   \end{align*}
   As the reverse inequality holds trivially for $\Leb^1$-a.e.~$t\in[0,1]\setminus E$ as noted above, the claim follows from the arbitrariness of $k$.
\end{proof}

The following results collect the conservation of global hyperbolicity and forward completeness under conformal transformation.

\begin{corollary}[Global hyperbolicity under conformal transformation]
   Let $(\mms,\bdtau,l)$ be a metric spacetime such that $l$ has compact emeralds. Suppose $l$ is upper semicontinuous and $\smash{l_+}$ is finite. Assume the metric spacetime $(\mms,\bdtau,l)$ has limit curves. Let $w\colon \mms\to\R$ be continuous such that it is bounded from above on every causal emerald in $\mms$. Then $(\mms,\boldsymbol{\tau},\smash{\rme^w\odot l})$ is globally hyperbolic.
\end{corollary}

\begin{proof}
    As an immediate consequence of \cref{Pr: causality}, $\smash{\rme^w\odot l}$ has compact emeralds. Indeed, if the causality relations $\leq$ and $\smash{\leq_q^w}$ coincide, then the causal emeralds are the same for both.

    On the other hand, by \cref{Pr:USC}, $\smash{\rme^w\odot l}$ is upper semicontinuous, which yields closedness of the causal relation induced by the conformal time separation function.
\end{proof}

\begin{corollary}[Forward completeness under conformal transformation]
    Let $(\mms,\bdtau,l)$ be a forward metric spacetime. Let $w\colon \mms\to\R$ be continuous. Then $(\mms,\boldsymbol{\tau},\smash{\rme^w\odot l})$ is forward.
\end{corollary}
\begin{proof}
    This is an immediate consequence of \cref{Pr: causality}, since forward completeness is only defined through the causal relation and the topology.
\end{proof}

\section{Sobolev calculus under weighted conformal transformations}\label{Sec:SobWCT}

For the rest of this work, we equip the metric spacetime $(\mms,\bdtau,l)$ with a \emph{reference measure} $\mathfrak{m}$, i.e.\ a Radon measure on $\mms$. 

\begin{definition}[Metric measure spacetime]\label{Def:mms}
A \emph{metric measure spacetime} is a quadruple $(\mms,\bdtau,l,\mathfrak{m})$, where $(\mms,\bdtau,l)$ is a metric spacetime (cf.\ \cref{Def:ms}) and $\mathfrak{m}$ is a Radon measure on $\mms$.
\end{definition}

The additional structure induced by the reference measure allows to do calculus in this non-smooth framework. In this chapter, we study the Sobolev calculus of Beran et al.\ \cite{beran-braun-calisti-gigli-mccann-ohanyan-rott-samann+-} under conformal transformations and changes of the reference measure. 

The change of the measure is done by introducing a \emph{weight}, namely via a continuous function  $v:\mms\to\R$ to construct $\mathfrak{m}_v:=\rme^v\,\mathfrak{m}$. Note that $\operatorname{spt}\mathfrak{m}_v=\operatorname{spt}\mathfrak{m}$. For many further properties regarding the Sobolev calculus of Beran et al.\ \cite{beran-braun-calisti-gigli-mccann-ohanyan-rott-samann+-} studied below, we need to impose the weight $v$ to be bounded in $\supp\meas$. 

Thus, for the rest of the section, we fix a $\log$-conformal factor $w\in\CC(\mms)$ and a bounded weight for the measure $v\in\CC(\mms)$. The process of obtaining a new metric measure spacetime $(\mms,\bdtau,\smash{\rme^w\odot l},\meas_v)$ is called \emph{weighted conformal transformation}.

In this chapter, more concretely, we address the change under weighted conformal transformation of the maximal weak subslope of causal functions, and the $p$-d'Alembert operator, and how the Sobolev-to-steepness property rises under such transformations.

\subsection{Maximal weak subslope}\label{Sec:MaxSubs}
This section is devoted to causal functions and to some basic elements of a calculus for them: forward and backward slopes, and the maximal weak subslope. Note that, in order to study the former, a reference measure is not needed. We refer to Beran et al.~\cite{beran-braun-calisti-gigli-mccann-ohanyan-rott-samann+-} for a detailed development of these notions. We then study how these objects change under weighted conformal transformations.

We fix a metric spacetime $(\mms,\bdtau,l)$.

\begin{definition}[Causal function]\label{Def: causal function}
    A function $f:\mms\to\bar{\R}$ is called an \emph{$l$-causal function} if it is monotone along the causal relation, i.e.\ $x\leq y$ implies $f(x)\leq f(y)$.
\end{definition}

Note that by \cref{Pr: causality}, a function $f:\mms\to\R$ is $l$-causal if and only if it is $\smash{\rme^w\odot l}$-causal for any $w\in\CC(\mms)$ and $q\in(0,1]$. Hence, in this work, we will refer to such functions simply as \emph{causal}.

We now introduce the concept of \emph{steepness}, which is an analog in Lorentzian geometry of Lipschitz continuity from metric geometry.

\begin{definition}[Steepness]
    Let $L\in[0,\infty]$ and $f:\mms\to\bar{\R}$. We say that $f$ is $L$-steep if for all $x,y\in\mms$,
    \begin{align*}
        f(y)-f(x)\geq L\,l(x,y).
    \end{align*}
\end{definition}

\begin{remark}[On steepness]\label{Re:steepness}
    Note that a function is causal if and only if it is 0-steep. Once we introduce a reference measure, the above definition will remain valid, but instead of asking for the inequality to hold for every $x,y\in\mms$, we instead will require that it holds for $\meas$-a.e.\ $x,y\in\mms$.
\end{remark}

In order to introduce differential calculus with causal functions in this non-smooth setting, a crucial step is to exploit the notion of causal speed to define a notion of ``modulus of differential'' by duality. A first attempt is to obtain an analog of the local Lipschitz constant available in metric geometry (cf.\ Ambrosio--Gigli--Savaré \cite{ambrosio-gigli-savare2008}), that reflects the causal character of the functions. This was introduced by Beran et al.\ {\cite[§3.1]{beran-braun-calisti-gigli-mccann-ohanyan-rott-samann+-}}. Before establishing the definition, we need to introduce the following. For $f:\mms\to\bar{\R}$ causal, we define
\begin{align}\label{Eq:fpm}
    f^+(y):=\inf_{z\in I^+(y)}f(z),\quad\text{and}\quad f^-(y):=\sup_{x\in I^-(y)}f(x),
\end{align}
where we employ the conventions in §\ref{Sec: conventions}. Their properties were studied in {\cite[Lem.\ 3.2]{beran-braun-calisti-gigli-mccann-ohanyan-rott-samann+-}}.

\begin{definition}[Local steepness constant]\label{Def: stf}
Let $f:\mms\to\bar{\R}$ be a causal function. The \emph{forward} and \emph{backward} slopes $\vert\partial^+ f\vert$ and $\vert\partial^-f\vert$, respectively, are defined as:
    \begin{align*}
    \vert\partial^+f\vert(x)&:=\sup\inf_{y\in U\cap J^+(x)}\frac{f^+(y)-f^-(x)}{l(x,y)},\\  \vert\partial^-f\vert(x)&:=\sup\inf_{z\in U\cap J^-(x)}\frac{f^+(x)-f^-(z)}{l(z,x)},
\end{align*}
where both suprema are taken over all neighbourhoods $U$ of $x$. The \emph{local steepness constant} of $f$, $\operatorname{st}(f):\mms\to[0,+\infty]$, is defined through the assignment
\begin{align*}
    \operatorname{st}(f)(x):=\min\{\vert\partial^+ f\vert(x),\vert\partial^- f\vert(x)\}.
\end{align*}
\end{definition}

The functions $\vert\partial^{\pm}f\vert$ mimic the ascending/descending slopes appearing in positive signature (cf.\ Ambrosio--Gigli--Savar\'e \cite{ambrosio-gigli-savare2008}). Furthermore, the local steepness constant rises as the Lorentzian analog of the local Lipschitz constant. Note that, while it is always true that an $L$-steep function $f$ satisfies $\operatorname{st}(f)(x)\geq L$ for all $x\in\mms$, the converse is not always true. However, under further regularity assumptions on the metric spacetime, global steepness can be obtained from the local steepness, as shown in the following result.

\begin{lemma}\label{Lem: local steep to steep}
   Let $(\mms,\bdtau,l)$ be an intrinsic metric spacetime, and let $f:\mms\to\bar{\R}$ be a causal function, and $L\in[0,\infty]$. If $\operatorname{st}(f)(x)\geq L$ for all $x\in\mms$, then $f$ is $L$-steep.
\end{lemma}

To prove this result, we use the following pathwise estimate relating the growth of a causal function along causal curves to its forward and backward slopes. We recall the proposition from \cite[Prop.~3.6]{beran-braun-calisti-gigli-mccann-ohanyan-rott-samann+-}.

\begin{proposition}[Pathwise growth exceeds integrated forward and backward slopes]\label{prop: pathwise fb slopes}
Let $f:\mms\to\bar{\R}$ be a causal function, and $\gamma:[0,1]\to\mms$ a causal curve. Then there is a Borel function $g:[0,1]\to[0,+\infty]$ with $g_t\geq\max\{\vert\partial^+f\vert,\vert\partial^-f\vert\}(\gamma_t)$ for every $t\in[0,1]$ and such that
    \begin{align*}%\label{Eq: pathwise fb slopes}
        f(\gamma_1)-f(\gamma_0)\geq\int_0^1g_t\,\vert\dot{\gamma}_t\vert\,\d t.
    \end{align*}
\end{proposition}

\begin{proof}[Proof of Lemma \ref{Lem: local steep to steep}]
   Let $x,y\in\mms$ such that $x\leq y$. 
   
  Assume $l(x,y)<\infty$. Since $\mms$ is intrinsic, for any $\varepsilon>0$ fixed there exists a curve $\gamma^{\varepsilon}\in\LCC_{x,y}([0,1];\mms)$ that is $\varepsilon$-almost optimal, i.e.\
   \begin{align*}
      \int_{[0,1]}\big\vert\dot\gamma^{\varepsilon}_r\big\vert\d r \geq l(x,y)-\varepsilon.
   \end{align*}
   
   On the other hand, since $\operatorname{st}(f)\geq L$, it holds that $\vert\partial^+f\vert,\vert\partial^-f\vert\geq L$ everywhere in $\mms$. Applying Proposition \ref{prop: pathwise fb slopes} to $\gamma^{\varepsilon}$, noting that the function $g$ provided therein also satisfies $g_t\geq L$ for all $t\in[0,1]$, we obtain
   \begin{align*}
       f(y)-f(x)\geq L\,\int_{[0,1]}\vert\dot{\gamma}^{\varepsilon}_r\vert\,\d r\geq L\,(l(x,y)-\varepsilon),
   \end{align*}
   where the last inequality follows immediately from the construction of $\gamma^{\varepsilon}$. Now, since the left-hand side is independent of $\varepsilon$, the inequality holds for any choice of $\varepsilon>0$. Thus, letting $\varepsilon\downarrow0$ concludes the proof. 

   If $l(x,y)=+\infty$, the case $L=0$ is trivial since $f$ is causal, so assume $L>0$. Since $(\mms,\bdtau,l)$ is intrinsic, for every $M>0$ there exists $\gamma^M\in\LCC_{x,y}([0,1];\mms)$ with
    \begin{align*}
        \int_{[0,1]}\big\vert\dot\gamma^M_r\big\vert\d r\geq M.
    \end{align*}
    Applying \cref{prop: pathwise fb slopes} to $\gamma^M$ as above, the function $g$ provided therein satisfies $g_t\geq L$ for every $t\in[0,1]$, whence
    \begin{align*}
        f(y)-f(x)\geq L\int_{[0,1]}\big\vert\dot\gamma^M_r\big\vert\d r\geq L\,M.
    \end{align*}
    Since $M>0$ was arbitrary, $f(y)-f(x)=+\infty=L\,l(x,y)$.
\end{proof}

From this point onwards, we introduce the reference measure $\mathfrak{m}$ in $\mms$, and work on the metric measure spacetime $(\mms,\bdtau,l,\mathfrak{m})$. 

\begin{remark}[On \cref{Lem: local steep to steep} I]\label{rem:local steep to steep I}
After fixing a reference measure $\meas$, the hypothesis $\operatorname{st}(f)\geq L$ cannot simply be weakened to hold $\meas$-a.e.\ to obtain the same conclusion $\meas$-a.e., since the proof uses the bound along every causal curve, and causal curves are typically $\meas$-negligible. An almost-everywhere version is instead encoded in the Sobolev-to-steepness property, cf.\ \cref{rem:local steep to steep II}.
\end{remark}

Given $t\in[0,1]$, the \emph{evaluation map} $\eval_t:\LCC([0,1];\mms)\to\mms$ is defined by $\eval_t(\gamma):=\gamma_t$.

\begin{definition}[Test plan]
    A measure $\bdpi\in\mathcal{P}(\LCC([0,1];\mms))$ is called a \emph{test plan} if it has bounded compression, i.e.\ there exists a constant $C>0$ such that $(\eval_t)_{\#}\bdpi\leq C\,\mathfrak{m}$ for every $t\in[0,1]$.
\end{definition}

\begin{definition}[Weak subslope]
    Let $f:\mms\to\bar{\R}$ be a causal function. A Borel function $G:\mms\to[0,+\infty]$ is called \emph{weak subslope} of $f$ if for every test plan $\bdpi$
    \begin{align*}
        \int[f(\gamma_1)-f(\gamma_0)]\,\d\bdpi(\gamma)\geq\int\int_0^1 G(\gamma_t)\,\vert\dot{\gamma}_t\vert\,\d t\,\d\bdpi(\gamma).
    \end{align*}
\end{definition}

\begin{theorem}[Maximal weak subslope {\cite[Thm.\ 3.14]{beran-braun-calisti-gigli-mccann-ohanyan-rott-samann+-}}]\label{Th: max weak subsl}
    There exists a unique, up to modifications on $\mathfrak{m}$-negligible sets, maximal function $\vert\rmd f\vert$ on $\mms$, called \emph{maximal weak subslope} of $f$, which is a weak subslope of $f$.
\end{theorem}

Note that the definition together with our infinity conventions ensure that in $\{f=\pm\infty\}$, the maximal weak subslope is $\vert\rmd f\vert=\infty$ $\meas$-a.e. 

The maximal weak subslope represents a Lorentzian analog of the notions of minimal upper gradient introduced and studied in positive signature by Koskela--MacManus \cite{koskela-macmanus1998}, Cheeger \cite{cheeger1999}, Shanmugalingam \cite{shanmugalingam2000}, and Ambrosio--Gigli--Savar\'e \cite{ambrosio-gigli-savare2014-calculus}. It also satisfies calculus rules {\cite[Props.\ 3.22, 3.23, 3.24]{beran-braun-calisti-gigli-mccann-ohanyan-rott-samann+-}} in analogy to the smooth setting.

We now introduce the property of infinitesimal Minkowskianity, which is inspired by the notion of infinitesimal Hilbertianity introduced by Gigli \cite{gigli2015}. It is based on requiring the usual parallelogram law to hold for $f+g$ and $f$, where these are required to be causal. 

\begin{definition}[Infinitesimal Minkowskianity]
    We call $(\mms,\bdtau,l,\meas)$ \emph{infinitesimally Minkowskian} if for every two causal functions $f,g:\mms\to\bar{\R}$, the following holds:
    \begin{align*}
        2\,\vert\rmd(f+g)\vert^2+2\,\vert\rmd f\vert^2=\vert\rmd g\vert^2+\vert\rmd(2f+g)\vert^2\quad\meas\text{-a.e.}
    \end{align*}
\end{definition}

In the smooth setting, infinitesimal Minkowskianity is a genuine distinction between being a Lorentzian or a non-Lorentzian Finsler manifold. In this abstract setting, a similar result holds {\cite[Thm.\ 4.16]{beran-braun-calisti-gigli-mccann-ohanyan-rott-samann+-}}.

We start with the study of these calculus elements under weighted conformal transformations. The following result adapts an argument by Han in the proof of {\cite[Prop.\ 3.3]{han2019}}.
\begin{lemma}[Local steepness constant under conformal transformation]\label{lem: steepness cte}
    Let $(\mms,\bdtau,l)$ be a locally causally convex metric spacetime. Let $w\colon \mms\to\R$ be continuous. Consider a causal function $f\colon \mms\to\bar{\R}$, and let $\operatorname{st}(f)$ and $\operatorname{st}_{w}(f)$ denote its local steepness constant in $(\mms,\bdtau,l)$ and $(\mms,\boldsymbol{\tau},\smash{\rme^w\odot l})$, respectively. Then
    \begin{align*}
        \vert\partial^+f\vert_{w}(x)\geq \rme^{-w(x)}\,\vert\partial^+f\vert(x)\quad\text{and}\quad \vert\partial^-f\vert_{w}(x)\geq \rme^{-w(x)}\,\vert\partial^-f\vert(x)
    \end{align*}
    for all $x\in\mms$. In particular, for all $x\in\mms$
    \begin{equation*}
        \operatorname{st}_{w}(f)(x)\geq \rme^{-w(x)}\operatorname{st}(f)(x).
    \end{equation*}
\end{lemma}
\begin{proof}
    Let $f^{\pm}_w$ denote the functions defined in \eqref{Eq:fpm} with respect to the chronological relation induced by $\smash{\rme^w\odot l}$. By \cref{Le:Caus}, $f^+_w\geq f^+$, and $f^-_w\leq f^-$. Let $J_w$ denote the causal relation with respect to $\smash{\rme^w\odot l}$, which, by \cref{Pr: causality}, agrees with $J$.
    
    Fix $x\in\mms$. By continuity of $w$ in $\mms$, for any $\varepsilon>0$, there exists a neighbourhood $U_{\varepsilon}$ of $x$ such that $\rme^{w(y)}\leq \rme^{w(x)+\varepsilon}$ for all $y\in U_{\varepsilon}$. Let $V_{\varepsilon}\subset U_\varepsilon$ be a causally convex neighbourhood of $x$, which exists by local causal convexity. Without loss of generality, we can choose the neighbourhoods appropriately so that $U_{\varepsilon_1}\subset U_{\varepsilon_2}$ and $V_{\varepsilon_1}\subset V_{\varepsilon_2}$ if $\varepsilon_1<\varepsilon_2$ and $U_{\varepsilon}\downarrow\{x\}$ as $\varepsilon\to0$. For $y\in V_{\varepsilon}\cap J^+_w(x)$,
    \begin{align*}
        \frac{f_w^+(y)-f_w^-(x)}{\smash{\rme^w\odot l}(x,y)}&\geq\frac{f^+(y)-f^-(x)}{\sup\!\Big\lbrace\int_{[0,1]}  \rme^{w(\gamma_t)}\,\big\vert\dot\gamma_t\big\vert\d t: \gamma\in \LCC_{x,y}([0,1];\mms)\Big\rbrace}\\
        &\geq\frac{f^+(y)-f^-(x)}{\rme^{w(x)+\varepsilon}\sup\!\Big\lbrace\int_{[0,1]}  \big\vert\dot\gamma_t\big\vert\d t: \gamma\in \LCC_{x,y}([0,1];\mms)\Big\rbrace}\\
        &\geq\rme^{-w(x)-\varepsilon}\,\frac{f^+(y)-f^-(x)}{l(x,y)},
    \end{align*}
    where local causal convexity was used. In particular,
    \begin{equation*}
        \inf_{y\in V_{\varepsilon}\cap J_w^+(x)} \frac{f_w^+(y)-f_w^-(x)}{\smash{\rme^w\odot l}(x,y)}\geq \inf_{y\in V_{\varepsilon}\cap J^+(x)}\rme^{-w(x)-\varepsilon}\,\frac{f^+(y)-f^-(x)}{l(x,y)}.
    \end{equation*}
    
    Taking the supremum over all $V_{\varepsilon}$ all causally convex neighbourhoods $V\subset U_\varepsilon$ of $x$, which form a neighbourhood base at $x$, and subsequently letting $\varepsilon\downarrow0$ gives
    \begin{equation*}
        \vert\partial^+f\vert_{w}(x)\geq \rme^{-w(x)}\,\vert\partial^+f\vert(x).
    \end{equation*}

    Analogously,
    \begin{equation*}
        \vert\partial^-f\vert_{w}(x)\geq \rme^{-w(x)}\,\vert\partial^-f\vert(x),
    \end{equation*}
    and this concludes the proof.
\end{proof}

\begin{proposition}[Maximal weak subslope under weighted conformal transformation]\label{Pr: maximal weak subslope}
Let $(\mms,\bdtau,l,\meas)$ be a metric measure spacetime such that chronological cones form a sub-basis of the topology. Let $w\colon \mms\to\R$ be continuous. Let $v\colon \mms\to\R$ be continuous and bounded. Consider a causal function $f\colon \mms\to\bar{\R}$, and let $\smash{\vert \rmd f\vert_{v,w}}$ and $\smash{\vert \rmd f\vert}$ denote its maximal weak subslope in $(\mms,\boldsymbol{\tau},\smash{\rme^w\odot l},\smash{\rme^v \mathfrak{m}})$ and $(\mms,\boldsymbol{\tau},l,\mathfrak{m})$, respectively. Then
\begin{equation*}
    \vert \rmd f\vert_{v,w}=\rme^{-w}\,\vert \rmd f\vert\qquad \mathfrak{m}\text{-a.e.}
\end{equation*}
\end{proposition}

\begin{proof}
    Let $\boldsymbol{\pi}\in\mathcal{P}(\LCC([0,1];\mms))$ be a test plan in $(\mms,\boldsymbol{\tau},\smash{\rme^w\odot l},\smash{\rme^v \mathfrak{m}})$. By definition, $\boldsymbol{\pi}$ has bounded compression, i.e.\ there exists a constant $C>0$ such that $(\eval_t)_{\#}\boldsymbol{\pi}\leq C\, \rme^v\,\mathfrak{m}$ for every $t\in[0,1]$. Since $v$ is bounded, there exists $C'>0$ such that $\rme^v\leq C'$ in $\mms$, and thus $(\eval_t)_{\#}\boldsymbol{\pi}\leq C\,C'\,\mathfrak{m}$. Therefore, $\boldsymbol{\pi}$ is also a test plan in $(\mms,\boldsymbol{\tau},l,\mathfrak{m})$.

    Let $G:\mms\to[0,+\infty]$ be a weak subslope for $f$ in $(\mms,\boldsymbol{\tau},l, \mathfrak{m})$. Therefore, it satisfies
    \begin{equation*}
        \int [f(\gamma_1)-f(\gamma_0)]\d\boldsymbol{\pi}(\gamma)\geq \int\int_0^1 G(\gamma_t)\vert\dot{\gamma}_t\vert\d t\d\boldsymbol{\pi}(\gamma)
    \end{equation*}
    for every test plan $\boldsymbol{\pi}$ in $(\mms,\boldsymbol{\tau},l, \mathfrak{m})$. In particular, using the observation from the previous paragraph, the inequality holds for any test plan $\boldsymbol{\pi}$ in $(\mms,\boldsymbol{\tau},\smash{\rme^w\odot l},\smash{\rme^v \mathfrak{m}})$. Hence, using \cref{Pr:Causalspeedchange}, the following inequality holds
    \begin{equation*}
        \int [f(\gamma_1)-f(\gamma_0)]\d\boldsymbol{\pi}(\gamma)\geq \int\int_0^1 G(\gamma_t)\,\rme^{-w(\gamma_t)}\,\vert\dot{\gamma}_t\vert_{w}\,\d t\d\boldsymbol{\pi}(\gamma)
    \end{equation*}
    for any test plan $\boldsymbol{\pi}$ in $(\mms,\boldsymbol{\tau},\smash{\rme^w\odot l},\smash{\rme^v \mathfrak{m}})$. By definition, this gives that $\rme^{-w}\,G$ is a weak subslope for $f$ in $(\mms,\boldsymbol{\tau},\smash{\rme^w\odot l},\smash{\rme^v \mathfrak{m}})$. In particular, $\rme^{-w}\vert\rmd f\vert $ is a weak subslope of $f$ in the conformally transformed metric measure spacetime, and hence
    \begin{equation*}
       \rme^{-w} \vert\rmd f\vert \leq \vert\rmd f\vert_{v,w}.
    \end{equation*}

    Similarly, if $\boldsymbol{\pi}\in\mathcal{P}(\LCC([0,1];\mms))$ is a test plan in $(\mms,\boldsymbol{\tau},l,\mathfrak{m})$, then it is also a test plan in $(\mms,\boldsymbol{\tau},\smash{\rme^w\odot l},\smash{\rme^v \mathfrak{m}})$. Indeed, since $v$ is bounded, there exists $\tilde{C}>0$ such that $\rme^v\geq\tilde{C}$ in $\mms$. If $C>0$ is a constant for which $(\eval_t)_{\#}\boldsymbol{\pi}\leq C\,\mathfrak{m}$ holds for all $t\in[0,1]$, then $(\eval_t)_{\#}\boldsymbol{\pi}\leq C' \rme^v\mathfrak{m}$, with $C'=C/\tilde{C}$. Arguing in the same way, we obtain
    \begin{equation*}
        \vert\rmd f\vert_{v,w} \leq \rme^{-w}\, \vert\rmd f\vert,
    \end{equation*}
    which terminates the proof.
\end{proof}

The following is an immediate consequence of \cref{Pr: maximal weak subslope}.

\begin{corollary}[Infinitesimal Minkowskianity under weighted conformal transformation]\label{cor:infmink}
    Let $(\mms,\bdtau,l,\meas)$ be a metric measure spacetime such that chronological cones form a sub-basis of the topology. Let $w\colon \mms\to\R$ be continuous. Let $v\colon \mms\to\R$ be continuous and bounded. $(\mms,\bdtau,l)$ is infinitesimally Minkowskian if and only if  $(\mms,\boldsymbol{\tau},\smash{\rme^w\odot l},\smash{\rme^v \mathfrak{m}})$ is infinitesimally Minskowskian.
\end{corollary}

\subsection{Sobolev-to-steepness}

A further interesting property of metric measure spacetimes that can be derived using the maximal weak subslope is the \emph{Sobolev-to-steepness} property. This is an analog of the Sobolev-to-Lipschitz property in positive signature introduced by Gigli {\cite[§4.1.3]{gigli2026splitting}}, which characterizes metric measure and Sobolev isometries.

In the same way that in positive signature 1-Lipschitz functions fully characterize the distance, the time separation function in a metric spacetime $(\mms,\bdtau,l)$ is characterized by 1-steep functions, via the duality formula
\begin{align*}
    l(x,y)=\inf\{f(y)-f(x)\ :\ f:\mms\to\bar{\R}\text{ is 1-steep}\}\quad\text{for all }x,y\in\mms.
\end{align*}

On the other hand, we have that every $f:\mms\to\bar{\R}$ that is 1-steep satisfies that $\vert\rmd f\vert\geq 1$, so it is clear that the following inequality holds for all $x,y\in\mms$: 
\begin{align}\label{Eq:Sov-to-ste}
    l(x,y)\geq\inf\{f(y)-f(x)\ :\ f:\mms\to\bar{\R}\text{ causal, }\vert\rmd f\vert\geq 1\ \meas\text{-a.e.}\}.
\end{align}

Without further assumptions, we cannot expect the inequality above to turn into an equality, since it is not known whether there is a gap between the class of 1-steep functions with that of causal functions satisfying $\vert\rmd f\vert\geq 1$ $\meas$-a.e.
The \emph{Sobolev-to-steepness} property describes which metric spacetimes satisfy that these sets are the same, and therefore there is an equality in \eqref{Eq:Sov-to-ste}. This property allows for the Sobolev calculus developed by Beran et al.\ \cite{beran-braun-calisti-gigli-mccann-ohanyan-rott-samann+-} to provide precise metric information about the underlying spacetime.
\begin{definition}[Sobolev-to-steepness property]
    Let $(\mms,\bdtau,l,\mathfrak{m})$ be a metric measure spacetime. We say that it has the \emph{Sobolev-to-steepness} property if every causal function $f:\mms\to\R$ with $\vert\rmd f\vert\geq 1$ $\mathfrak{m}$-a.e.\ is 1-steep for $l$ on $\operatorname{spt}\mathfrak{m}$.
\end{definition}

The property was introduced by Beran et al.\ {\cite[Def.\ 5.13]{beran-braun-calisti-gigli-mccann-ohanyan-rott-samann+-}} to show a non-smooth Hawking--King--McCarthy theorem {\cite[Thm.\ 5.16]{beran-braun-calisti-gigli-mccann-ohanyan-rott-samann+-}}. Furthermore, they provide sufficient conditions under which the Sobolev-to-steepness property holds, namely, synthetic timelike curvature bounds {\cite[Thm.\ 5.17]{beran-braun-calisti-gigli-mccann-ohanyan-rott-samann+-}}.

\begin{remark}[On \cref{Lem: local steep to steep} II]\label{rem:local steep to steep II}
    As we point out in \cref{rem:local steep to steep I}, a version of \cref{Lem: local steep to steep} where both the assumption and the conclusion hold $\meas$-a.e.\ can be achieved under the Sobolev-to-steepness property. Indeed, if $\operatorname{st}(f)(x)\geq L$ for $\meas$-a.e.\ $x\in\mms$, then $\vert\rmd f\vert\geq L$ for $\meas$-a.e.\ $x\in\mms$. Sobolev-to-steepness then yields 1-steepness of $f$ on $\supp\meas$.
\end{remark}

In what follows, we show how the Sobolev-to-steepness property rises under conformal transformations for metric measure spacetimes satisfying certain structural properties. Our proof closely follows that developed for $\operatorname{RCD}^*$ spaces by Han {\cite[Prop.\ 3.8]{han2019}}. In order to use a similar argument, we need to guarantee the existence of test plans for suitable pairs of probability measures. This last condition would be immediately fulfilled if the resulting metric measure spacetime satisfied suitable notions of synthetic curvature bounds, such as the $\operatorname{TMCP}$ condition (which, note that, as discussed above, would be enough to obtain the Sobolev-to-steepness property, after {\cite[Thm.\ 5.17]{beran-braun-calisti-gigli-mccann-ohanyan-rott-samann+-}}). However, it is not clear how weighted conformal transformations change synthetic curvature bounds. Moreover, we want to formulate the result in the largest generality possible. Thus, we adopt a technical assumption to overcome this issue.

\begin{proposition}[Sobolev-to-steepness under weighted conformal transformation]\label{Pr:sobtostep}
    Let $(\mms,\bdtau,l,\mathfrak{m})$ be a locally causally convex metric measure spacetime such that chronological cones form a sub-basis of the topology, and suppose $l$ is lower semicontinuous and that $\bdtau$ contains the chronological topology. Assume that $\supp\meas=\mms$. Let $w\colon \mms\to\R$ be continuous, and let $v\colon \mms\to\R$ be continuous and bounded. 
    
    Assume that the following holds. For every fixed point $x\in\mms$ and every probability measure $\mu_1$ (resp.\ $\mu_0$) supported on $J^+(x)$ (resp.\ $J^-(x)$) satisfying $\mu_1\leq C\,\meas$ (resp.\ $\mu_0\leq C\,\meas$) for some $C>0$, there exists a dynamical plan $\bdpi\in\mathcal{P}(\Geo(\mms))$ such that $(\eval_0,\eval_1)_{\#}\bdpi=(\delta_x,\mu_1)$ (resp.\ $(\mu_0,\delta_x)$), and for every $\eta\in(0,1)$, there exists a constant $C_{\eta}>0$ such that $(\eval_t)_{\#}\bdpi\leq C_{\eta}\,\meas$ for all $t\in(\eta,1]$ (resp.\ $t\in[0,1-\eta)$). 
    
    Then, $(\mms,\boldsymbol{\tau},\smash{\rme^w\odot l},\smash{\rme^v \mathfrak{m}})$ satisfies the Sobolev-to-steepness property.
\end{proposition}

\begin{proof}
    Let $f:\mms\to\R$ be a causal function satisfying $\vert\rmd f\vert_{v,w}\geq 1$ $\meas_v$-a.e.\ (thus $\meas$-a.e.). Let us prove that $f$ is 1-steep for $\smash{\rme^w\odot l}$. By \cite[Lem.\ 3.2]{beran-braun-calisti-gigli-mccann-ohanyan-rott-samann+-}, we may replace $f$ by its upper semicontinuous representative, which we continue to denote by $f$. Note that the maximal weak subslope and the steepness constant are unaffected (cf.\ {\cite[Prop.\ 3.22]{beran-braun-calisti-gigli-mccann-ohanyan-rott-samann+-}} and Remark \ref{Re:steepness}).

    By Proposition \ref{Pr: maximal weak subslope}, it holds that $\vert\rmd f\vert\geq\rme^w$ $\mathfrak{m}$-a.e. We claim that $\vert\partial^+f\vert(x)\geq\operatorname{ess}\inf_{y\in U_x}\vert\rmd f\vert(y)$ for $\meas$-a.e.\ $x$, where $U_x:=U\cap J^+(x)$, with $U$ any causally convex neighbourhood of $x$.

    Fix $y\in\supp(\mathfrak m\vert_{U_x})$ such that $l(x,y)>0$. Let $\varepsilon>0$, and apply the definition of lower semicontinuity of $l(x,\cdot)$ at $y$ to get a neighbourhood $U^{\varepsilon}_y$ such that $l(x,y')\geq l(x,y)-\varepsilon$ for all $y'\in U^{\varepsilon}_y$, and choose it so that $U^{\varepsilon}_y\downarrow\{y\}$ as $\varepsilon\to0$. Define $U^{\varepsilon}_{x,y}:=U_x\cap U^{\varepsilon}_y$, which is non-empty, as $y\in U^{\varepsilon}_{x,y}$. Since $y\in\supp(\meas\vert_{U_x})$, we have $\meas(U_{x,y}^\varepsilon)>0$ for every $\varepsilon>0$.

   Consider the probability measures $\mu_0:=\delta_x$ and $\mu_1^{\varepsilon}:=\frac{1}{\mathfrak{m}(U^{\varepsilon}_{x,y})}\mathfrak{m}\vert_{U^{\varepsilon}_{x,y}}$. Take the dynamical plan $\bdpi\in\mathcal{P}(\Geo(\mms))$ given by the assumptions. Let $\eta>\eta'>0$, since there exists $C_{\eta'}>0$ such that $(\eval_t)_{\#}\bdpi\leq C_{\eta'}\,\mathfrak{m}$ for all $t\in(\eta',1]$, $(\Restr_\eta^1)_{\#}\bdpi$ is a test plan. Then,
    \begin{align*}
        \int f(\gamma_1)-f&(\gamma_0)\d\bdpi(\gamma) \geq \int\int_\eta^1\vert\rmd f\vert(\gamma_t)\vert\dot{\gamma}_t\vert\d t\d\boldsymbol{\pi}(\gamma) \\
        &\geq (1-\eta)\left(\operatorname{ess}\inf_{z\in U_x}\vert\rmd f\vert(z)\right)(l(x,y)-\varepsilon),
    \end{align*}
    where in the last line we have used the causal convexity of $U$ and the lower semicontinuity of $l$. Since $f$ is upper semicontinuous and
$U_{x,y}^{\varepsilon}\subseteq U_y^\varepsilon\downarrow\{y\}$, we have
\begin{align*}
    \limsup_{\varepsilon\downarrow0}
\frac{1}{\mathfrak m(U_{x,y}^{\varepsilon})}
\int_{U_{x,y}^{\varepsilon}} f\,\d\mathfrak m
\leq f(y).
\end{align*}
Then, taking $\varepsilon,\eta\to0$ above,
    \begin{equation*}
        \frac{f(y)-f(x)}{l(x,y)}\geq \operatorname{ess}\inf_{z\in U_x}\vert\rmd f\vert(z).
    \end{equation*}
    Note that this equation also holds trivially for $y\in\supp(\mathfrak m\vert_{U_x})$ such that $l(x,y)=0$ by our infinity conventions. Therefore, using the definition of the forward slope at $x$ (cf.\ \cref{Def: stf}),
    \begin{equation*}
        \vert\partial^+f\vert(x)\geq \operatorname{ess}\inf_{z\in U_x}\vert\rmd f\vert(z)\quad\mathfrak{m}\text{-a.e.}.
    \end{equation*}

    Using an analogous argument with the lower semicontinuous representative of $f$ {\cite[Lem.\ 3.2]{beran-braun-calisti-gigli-mccann-ohanyan-rott-samann+-}}, we obtain
    \begin{equation*}
        \vert\partial^-f\vert(x)\geq \operatorname{ess}\inf_{z\in V_x}\vert\rmd f\vert(z)\quad\mathfrak{m}\text{-a.e.,}
    \end{equation*}
    where $V_x:=U\cap J^-(x)$, and therefore conclude that
    \begin{equation*}
        \operatorname{st}(f)(x)\geq \operatorname{ess}\inf_{z\in U_x\cup V_x}\vert\rmd f\vert(z)\quad\mathfrak{m}\text{-a.e.}
    \end{equation*}

    Since by Lemma \ref{lem: steepness cte} $\operatorname{st}_{w}(f)\geq\rme^{-w}\,\operatorname{st}(f)$ $\mathfrak{m}$-a.e., we conclude that
    \begin{align*}
        \operatorname{st}_{w}(f)(x)&\geq\rme^{-w(x)}\,\operatorname{st}(f)(x)\\
        &\geq \rme^{-w(x)}\,\sup_U\left(\operatorname{ess}\inf_{z\in U_x\cup V_x}\vert\rmd f\vert(z)\right)\\
        &\geq \rme^{-w(x)}\, \rme^{w(x)}= 1\quad\mathfrak{m}\text{-a.e.,}
    \end{align*}
    where in the last inequality we have used that $\vert\rmd f\vert\geq\rme^w$ $\meas$-a.e.\ and the continuity of $w$.

    Finally, by construction of the conformal time separation function, we know that $(\mms,\boldsymbol{\tau},\smash{\rme^w\odot l},\smash{\rme^v \mathfrak{m}})$ is an intrinsic metric measure spacetime (cf.\ \cref{Pr:Causalspeedchange}). Since $\supp\meas=\mms$, using Lemma \ref{Lem: local steep to steep}, we conclude that $f$ is 1-steep for $\smash{\rme^w\odot l}$, as desired.
\end{proof}

\begin{remark}
As pointed out above, the proof of the Sobolev-to-steepness property requires a technical assumption ensuring the existence of sufficiently well-localized dynamical plans. More precisely, we require that, for the class of endpoint measures under consideration, there exists a dynamical plan concentrated on timelike geodesics satisfying the desired localization properties. This condition is guaranteed under several stronger assumptions. For instance, as discussed above, synthetic curvature-dimension conditions such as TMCP or TCD imply this property (by providing dynamical \emph{optimal} plans). A weaker alternative would be to assume a Lorentzian analogue of the bounded interpolation property (BIP) introduced by Gigli--Nobili \cite{gigli-nobili2022} in the Riemannian setting. The BIP is a first-order condition that, in particular, can be used to prove the independence of the minimal weak upper gradients from the exponent $p$ (i.e.\ the Riemannian counterpart of the maximal weak subslope in \cref{Th: max weak subsl}). Moreover, BIP is stable under pointed measure-Gromov--Hausdorff convergence and is satisfied by a broad class of spaces enjoying synthetic curvature-dimension conditions \cite{gigli-nobili2022}. A Lorentzian version incorporating the corresponding causal localization of the interpolating geodesics would therefore provide a natural, and potentially weaker, hypothesis for our purposes.
\end{remark}

\subsection{$p$-d'Alembertian}

This chapter studies the notions of horizontal and vertical differentiation and how they give rise to a distributional $p$-d'Alembert operator in metric measure spacetimes. We provide a study of how these objects transform under weighted conformal transformations.

\subsubsection{Horizontal and vertical differentiation}

This section is devoted to introducing the concepts of horizontal and vertical differentiation, developed by Beran et al.\ {\cite{beran-braun-calisti-gigli-mccann-ohanyan-rott-samann+-}} building on the corresponding notions introduced by Gigli {\cite{gigli2015}} in positive signature. Both notions aim to describe how to differentiate a causal function $\u$. Vertical differentiation studies the variation of $\u$ ``in the direction'' of a \emph{not necessarily causal} function $f$, whereas horizontal differentiation relies on test plans and describes the variation of $\u$ ``along the curves'' in a test plan. 

For the rest of the section, fix a metric measure spacetime $(\mms,\bdtau,l,\meas)$, and let $\u$ denote an $l$-causal function on $\mms$.

We begin by introducing the notion of horizontal derivative (cf.\ {\cite[§4.1]{beran-braun-calisti-gigli-mccann-ohanyan-rott-samann+-}}).

\begin{definition}[Horizontal derivative]
    Let $\bdpi\in\mathcal{P}(\LCC([0,1];\mms))$ be a test plan. The \emph{horizontal derivative} of $\u$ along $\bdpi$ is the limit
    \begin{align}\label{Eq: horizontal derivative}
        \lim_{t\downarrow0}\int\frac{\u(\gamma_t)-\u(\gamma_0)}{t}\,\d\bdpi(\gamma).
    \end{align}
\end{definition}

It is not clear \textit{a priori} when the limit \eqref{Eq: horizontal derivative} exists. However, Beran et al.\ (cf.\ {\cite[Prop.\ 4.1]{beran-braun-calisti-gigli-mccann-ohanyan-rott-samann+-}}) obtained a lower bound by showing a non-smooth analogue of the Fenchel--Young inequality. More precisely, under suitable assumptions, for $p,q<1$, the inequality reads as follows
\begin{equation}\label{Eq: nonsmooth FY}
    \begin{aligned}
     \liminf_{t\downarrow0}\int\frac{\u(\gamma_t)-\u(\gamma_0)}{t}\,\d\bdpi(\gamma)&\geq\frac{1}{p}\int\vert\rmd\u\vert^p(\gamma_0)\,\d\bdpi(\gamma)\\
     &\qquad+\liminf_{t\downarrow0}\frac{1}{t\,q}\int\int_{0}^t\vert\dot{\gamma}_r\vert^q\,\d r\,\d\bdpi(\gamma).
\end{aligned}
\end{equation}

This lower bound suggests a natural choice for a particular test plan, namely one which gives the reverse inequality in \eqref{Eq: nonsmooth FY} (thus equality). Such a test plan is said to \emph{represent the initial $p$-gradient of $\u$}.

Having introduced the horizontal derivative for causal functions, we turn our attention to presenting the concept of vertical derivative. First, we introduce the space of \emph{perturbations} of a causal function, which should be thought of as the tangent space to the space of causal functions at $\u$.

\begin{definition}[Perturbations of causal functions]
    A measurable function $f:\mms\to\bar{\R}$ is said to be a \emph{perturbation} of $\u$ if there exists some $\varepsilon>0$ for which $\u+\varepsilon\,f$ is a causal function. The class of all perturbations of $\u$ is denoted by $\operatorname{Pert}(\u)$. 
\end{definition}

\begin{definition}[Vertical right derivative]
    Let $(\mms,\bdtau,l,\meas)$ be a metric measure spacetime, $\u:\mms\to\bar{\R}$ a causal function and $f\in\operatorname{Pert}(\u)$. We define the \emph{vertical right derivative} $\smash{\rmd^+f(\nabla \u)\,\vert\rmd \u\vert^{p-2}}:\mms\to\bar{\R}$ as
    \begin{align*}
         \rmd^+f(\nabla \u)\,\vert\rmd\u\vert^{p-2}: = \begin{cases}
        \displaystyle\lim_{\varepsilon\downarrow0}\frac{\vert\rmd(\u+\varepsilon f)\vert^p-\vert\rmd\u\vert^p}{p\,\varepsilon} & \textnormal{if } \vert\rmd\u\vert<+\infty,\\
        \displaystyle0 & \textnormal{otherwise}.
    \end{cases}
    \end{align*}
\end{definition}

Note that the expression defined above should be considered as one, not as a product of $\vert\rmd\u\vert^{p-2}$ and (the non-defined quantity) $\rmd^+f(\nabla\u)$. Under some assumptions on the metric measure spacetime, namely infinitesimal Minkowskianity {\cite[Thm.\ 4.16]{beran-braun-calisti-gigli-mccann-ohanyan-rott-samann+-}}, one can define this latter quantity, and hence interpret the vertical right derivative as an actual product of two distinct elements. In any case, the notation above is justified by results that we will refer to in the following section, leading to the definition of a $p$-d'Alembert operator in the synthetic setting of metric measure spacetimes.

The following result collects some basic calculus rules for the vertical right derivative. For further properties, see {\cite[Props.\ 4.11, 4.12]{beran-braun-calisti-gigli-mccann-ohanyan-rott-samann+-}}.

\begin{proposition}[Calculus rules {\cite[Prop.\ 4.11]{beran-braun-calisti-gigli-mccann-ohanyan-rott-samann+-}}]\label{Pr: calculus rules}
    Let $\u$ be an $l$-causal function, and let $f$ and $g$ be finite perturbations of $\u$. Then the following hold.
    \begin{enumerate}[label=(\roman*)]
    \item \emph{Comparison from the left}. Let $f:\mms\to\bar{\R}$ be such that $\pm f\in\operatorname{Pert}(\u)$. Then
    \begin{align*}
    \rmd^+f(\nabla\u)\,\vert\rmd\u\vert^{p-2}\leq-\rmd^+(-f)(\nabla\u)\,\vert\rmd\u\vert^{p-2}\quad\meas\text{-a.e. on }\{\vert\rmd\u\vert>0\}.
\end{align*}
        \item \emph{Chain rule}. Assume $\varphi$ is a nondecreasing, continuously differentiable Lipschitz continuous function. Then
        \begin{align*}
            \rmd^+(\varphi\circ f)(\nabla \u)\,\vert\rmd \u\vert^{p-2}=\varphi'\circ f\,\rmd^+f(\nabla \u)\,\vert\rmd \u\vert^{p-2}\quad\mathfrak{m}\text{-a.e.}
        \end{align*}
        \item \emph{Leibniz rule}. Assume $f$ and $g$ are non-negative. Then
        \begin{align*}
            \rmd^+(f\,g)(\nabla \u)\,\vert\rmd \u\vert^{p-2}\geq f\,\rmd^+g(\nabla \u)\,\vert\rmd \u\vert^{p-2}+g\,\rmd^+f(\nabla \u)\,\vert\rmd \u\vert^{p-2}\quad\mathfrak{m}\text{-a.e.}
        \end{align*}
    \end{enumerate}
\end{proposition}

Though defined using different elements, both notions of differentiation introduced above are connected. In particular, for a test plan $\bdpi$ representing the initial $p$-gradient of $\u$, and every $f\in\operatorname{Pert}(\u)$, the following first order differentiation formula holds (cf.\ {\cite[Thm.\ 4.5]{beran-braun-calisti-gigli-mccann-ohanyan-rott-samann+-}})
\begin{align}\label{Eq: 1st order diff}
    \liminf_{t\downarrow0}\int\frac{f(\gamma_t)-f(\gamma_0)}{t}\,\d\bdpi(\gamma)\geq\int \rmd^+f(\nabla\u)\,\vert\rmd\u\vert^{p-2}(\gamma_0)\,\d\bdpi(\gamma).
\end{align}

Note that, when introducing the horizontal derivative, we required the function on the left-hand side above to be causal. However, there is no obstruction to establishing this limit for an arbitrary function on $\mms$, and causality is only needed in order to establish the non-smooth Fenchel--Young inequality. In the proof of \eqref{Eq: 1st order diff}, \eqref{Eq: nonsmooth FY} is applied to $\u+\varepsilon f$, where $\varepsilon>0$ is chosen so that $\u+\varepsilon f$ is causal. If we further assume infinitesimal Minkowskianity, \eqref{Eq: 1st order diff} turns into an equality {\cite[Thm.\ 4.6]{beran-braun-calisti-gigli-mccann-ohanyan-rott-samann+-}}, which upgrades the bound \eqref{Eq: 1st order diff} into a genuine first order derivative formula equating the horizontal and vertical derivatives.

The next result explores the relationship between the vertical right derivatives computed in the original and the conformally transformed metric measure spacetimes.

\begin{proposition}[Vertical right derivative under weighted conformal transformation]\label{Prop: vertical derivative}
    Let $(\mms,\bdtau,l,\meas)$ be a metric measure spacetime such that chronological cones form a sub-basis of the topology. Let $w\colon \mms\to\R$ be continuous and let an exponent $p\in (-\infty,1]\setminus \{0\}$ be fixed. Let $v\colon \mms\to\R$ be continuous and bounded. Let $\u:\mms\to\bar{\R}$ be a causal function and $f\in\operatorname{Pert}(\u)$. Then
    \begin{align*}
        \rmd^+f(\nabla \u)\,\vert\rmd\u\vert^{p-2}_{v,w}=\rme^{-pw}\,\rmd^+f(\nabla \u)\,\vert\rmd\u\vert^{p-2}.
    \end{align*}
\end{proposition}
\begin{proof}
Note that, by Proposition \ref{Pr: maximal weak subslope} and our infinity conventions, we have the following equalities of sets: $\{\vert\rmd\u\vert\in[0,+\infty)\}=\{\vert\rmd\u\vert_{v,w}\in[0,+\infty)\}$ and $\{\vert\rmd \u\vert=+\infty\}=\{\vert\rmd\u\vert_{v,w}=+\infty\}$. Hence, the result is trivial on $\{\vert\rmd\u\vert=+\infty\}$.

On $\{\vert\rmd\u\vert\in[0,+\infty)\}$, 
    \begin{align*}
        \rmd^+f(\nabla \u)\,\vert\rmd\u\vert^{p-2}_{v,w}&=\lim_{\varepsilon\downarrow0}\frac{(\vert\rmd(\u+\varepsilon f)\vert_{v,w})^p-(\vert\rmd\u\vert_{v,w})^p}{p\,\varepsilon}\\
        &=\lim_{\varepsilon\downarrow0}\rme^{-pw}\,\frac{\vert\rmd(\u+\varepsilon f)\vert^p-\vert\rmd\u\vert^p}{p\,\varepsilon}\\
        &=\rme^{-pw}\,\rmd^+f(\nabla\u)\,\vert\rmd\u\vert^{p-2},
    \end{align*}
    where in the second equality we have used the relationship between maximal weak subslopes given by Proposition \ref{Pr: maximal weak subslope}.
\end{proof}

\subsubsection{$p$-d'Alembertian}

In this section, we introduce the distributional notion of $p$-d'Alembertian of Beran et al.\ \cite{beran-braun-calisti-gigli-mccann-ohanyan-rott-samann+-}. 
The first order differentiation formula \eqref{Eq: 1st order diff} plays a key role in the proof of the d'Alembert comparison theorems of Beran et al.\ {\cite[§5.5]{beran-braun-calisti-gigli-mccann-ohanyan-rott-samann+-}}, which relate the vertical right derivative of the time separation function to the curvature bounds in the synthetic setting, in analogy with classical results such as as Eschenburg's d'Alembert comparison theorem {\cite[§5]{eschenburg1988}}.

For the remainder of the section, let $p\in(-\infty,1)\setminus\{0\}$ and $\u:\mms\to\R$ be a causal function on an open subset $U$ of $\mms$ with $\vert\rmd\u\vert>0$ $\mathfrak{m}\resmes U$-a.e.

In what follows, we introduce a distributional notion of the $p$-d'Alembertian, following Beran et al. \cite{beran-braun-calisti-gigli-mccann-ohanyan-rott-samann+-}. The underlying idea is to define the operator through the integration-by-parts identity available in the smooth setting, namely by associating to a \textit{suitable} test function  $f$ the quantity $\int\rmd f(\nabla\u)\,\vert\rmd\u\vert^{p-2}\,\d\meas$. 

However, in our setting, note that we do not really have a definition yet of $\rmd f(\nabla\u)\,\vert\rmd\u\vert^{p-2}$, but of $\rmd^+ f(\nabla\u)\,\vert\rmd\u\vert^{p-2}$ (right derivative). To overcome this, we may introduce an analogous definition of \emph{vertical left derivative}, given for any measurable function $f$ such that $-f\in\operatorname{Pert}(\u)$, by $\rmd^-f(\nabla\u)\,\vert\rmd\u\vert^{p-2}:=-\rmd^+(-f)(\nabla\u)\,\vert\rmd\u\vert^{p-2}$
whenever $\vert\rmd\u\vert<+\infty$, and 0 otherwise. In general, the left and vertical right derivatives are related only through the comparison from the left property in Proposition \ref{Pr: calculus rules}. However, under infinitesimal Minkowskianity {\cite[Thm.\ 4.6]{beran-braun-calisti-gigli-mccann-ohanyan-rott-samann+-}} they agree $\meas\text{-a.e. on }\{\vert\rmd\u\vert>0\}$, which motivates the definition of the $p$-d'Alembert operator in infinitesimally Minkowskian metric measure spacetimes.

Thus, let us introduce the set of \emph{symmetric perturbations},
\begin{align*}
    \operatorname{Pert}^{\operatorname{sym}}(\u):=\{f:\mms\to\R\ :\ f,-f\in \operatorname{Pert}(\u)\}.
\end{align*} 

Within this class of perturbations, we further define
\begin{align*}
    \operatorname{Pert}^{\operatorname{sym}}_{\operatorname{be}}(\u,U):=\{f\in\operatorname{Pert}^{\operatorname{sym}}(\u):\ \supp f\subset U &\text{ is contained in an emerald}\\&\qquad\qquad\qquad\text{ and $f$ is bounded}\}.
\end{align*}

A final definition before introducing the $p$-d'Alembertian is in order, which is related to the regularity of the operator we will introduce.

\begin{definition}[Weak Radon functional]
    A map $T$ defined on $\operatorname{Pert}_{\operatorname{be}}^{\operatorname{sym}}(\u,U)$ is \emph{non-negatively linear} if $T(\lambda f+g)=\lambda T(f)+T(g)$ for all $f,g\in\operatorname{Pert}_{\operatorname{be}}^{\operatorname{sym}}(\u,U)$ and $\lambda>0$.
    
    $T$ is called a \emph{weak Radon functional} on $U$ if it is non-negatively linear and for every compact subset $W$ of $U$ there is a constant $C$ such that for every $f\in\operatorname{Pert}_{\operatorname{be}}^{\operatorname{sym}}(\u,U)$ with support in $W$,
    \begin{align*}
        \vert T(f)\vert\leq C\,\lVert f\rVert_{\infty}.
    \end{align*}
\end{definition}

The following definition is natural.

\begin{definition}[$p$-d'Alembertian {\cite[Def.\ 5.30]{beran-braun-calisti-gigli-mccann-ohanyan-rott-samann+-}}]\label{Def: p d'alembertian}
    We say that \emph{$\u$ lies in the domain of the $p$-d'Alembertian}, and write $\u\in\mathcal{D}(\square_p\resmes U)$, if there exists a weak Radon functional $T$ on $\operatorname{Pert}_{\operatorname{be}}^{\operatorname{sym}}(\u,U)$ such that for every $f\in\operatorname{Pert}_{\operatorname{be}}^{\operatorname{sym}}(\u,U)$,
    \begin{equation*}
        \int_{\mms}\rmd^+f(\nabla \u)\vert\rmd\u\vert^{p-2}\d\mathfrak{m}\leq -T(f).
    \end{equation*}
    We denote the set of such functionals $T$ as $\smash{\square_p\u\resmes U}$.
\end{definition}

Moving on to the study of the change of the $p$-d'Alembertian under weighted conformal transformation, we assume that $(\mms,\bdtau,l,\mathfrak{m})$ is infinitesimally Minkowskian. By \cref{cor:infmink}, so is $(\mms,\boldsymbol{\tau},\smash{\rme^w\odot l},\smash{\rme^v \mathfrak{m}})$, and therefore \cref{Def: p d'alembertian} makes sense in this space.

\begin{proposition}[$p$-d'Alembertian under weighted conformal transformation]\label{Pr:dAlembert}
    Let $(\mms,\bdtau,l,\meas)$ be a metric measure spacetime such that chronological cones form a sub-basis of the topology. Let $w\colon \mms\to\R$ be continuous. Let $v\colon \mms\to\R$ be continuous and bounded, and let an exponent $p\in (-\infty,1]\setminus \{0\}$ be fixed. Fix a causal function $\u:\mms\to\R$. Assume that  $v-pw\in\operatorname{Pert}^{\operatorname{sym}}_{\operatorname{b}}(\u,U)$ and $\rmd^+(v-pw)(\nabla \u)\,\vert\rmd \u\vert_{v,w}^{p-2}$ is locally $\mathfrak{m}\resmes U$-integrable. Let $\smash{\square_p^{v,w}\u\resmes U}$ denote the set of $p$-d'Alembertians of $\u$ on $U$ with respect to the metric measure spacetime $(\mms,\boldsymbol{\tau},\smash{\rme^w\odot l},\smash{\rme^v \mathfrak{m}})$. Letting $\smash{\square_p\u\resmes U}$ denote the same set with respect to $(\mms,\boldsymbol{\tau},l,\mathfrak{m})$, it holds that for every $T\in\smash{\square_p\u\resmes U}$, the functional $R$ defined on $\operatorname{Pert}_{\operatorname{be}}^{\operatorname{sym}}(\u,U)$ defined by
    \begin{equation*}
        R(f):=T(\rme^{v-pw}\,f) +\int_{\mms}f\,\rmd^+(v-pw)(\nabla \u)\,\vert\rmd\u\vert_{v,w}^{p-2}\,\d\mathfrak{m}_v
    \end{equation*}
    belongs to $\smash{\square_p^{v,w}\u\resmes U}$.
\end{proposition}

\begin{proof}
    First, note that if $f\in\operatorname{Pert}_{\operatorname{be}}^{\operatorname{sym}}(\u,U)$, then so is $\rme^{v-pw}\,f$. Indeed, since we assume $v-pw\in\operatorname{Pert}^{\operatorname{sym}}_{\operatorname{b}}(\u,U)$, we have that $\rme^{v-pw}\in\operatorname{Pert}^{\operatorname{sym}}_{\operatorname{b}}(\u,U)$. The latter is true since $v-pw$ is bounded. Then, the claim follows from {\cite[Lem.\ 4.9]{beran-braun-calisti-gigli-mccann-ohanyan-rott-samann+-}}. Note that the cited result requires the perturbations to be nonnegative, which in this case can be ignored, since we are taking perturbations in $\operatorname{Pert}^{\operatorname{sym}}(\u)$.

    The operator $R$ is a weak Radon functional. Indeed, nonnegative linearity follows from that of $T$ and linearity of the integral. Moreover, given any $f\in\operatorname{Pert}_{\operatorname{be}}^{\operatorname{sym}}(\u,U)$, there is a constant $C_1>0$ such that $\vert T(f)\vert\leq C_1\lVert f\rVert_{\infty}$, and a constant $C_2>0$ such that $\int_{\mms}f\,\rmd^+(v-pw)(\nabla \u)\,\vert\rmd\u\vert_{v,w}^{p-2}\,\d\mathfrak{m}_v\leq C_2\rVert f\rVert_{\infty}$, so it immediately follows that $\vert R(\rme^{v-pw}\,f)\vert\leq C\lVert f\rVert_{\infty}$, where $C:=C_1\,\sup\rme^{v-pw}+C_2$.

    Finally, to see that $R\in\smash{\square_p^{v,w}\u\resmes U}$, we need to check the defining inequality in \cref{Def: p d'alembertian}.
    \begin{align*}
        \int_{\mms}\rmd^+f(\nabla\u)\,\vert\rmd\u\vert_{v,w}^{p-2}\,\d\mathfrak{m}_v &=\int_{\mms}\rme^{-pw}\,\rmd^+f(\nabla\u)\,\vert\rmd\u\vert^{p-2}\,\d\mathfrak{m}_v\\
        &\leq \int_{\mms} \rmd^+(\rme^{v-pw}\,f)(\nabla\u)\,\vert\rmd\u\vert^{p-2}\,\d\mathfrak{m}\\
        &\qquad\qquad-\int_{\mms}f\rmd^+(\rme^{v-pw})(\nabla\u)\,\vert\rmd\u\vert^{p-2}\,\d\mathfrak{m}\\
        &=\int_{\mms} \rmd^+(\rme^{v-pw}\,f)(\nabla\u)\,\vert\rmd\u\vert^{p-2}\,\d\mathfrak{m}\\
        &\qquad\qquad -\int_{\mms}f\,\rme^{v-pw}\,\rmd^+(v-pw)(\nabla\u)\,\vert\rmd\u\vert^{p-2}\,\d\mathfrak{m}\\
        &\leq -T(\rme^{v-pw}\,f)\\
        &\qquad\qquad -\int_{\mms}f\,\rmd^+(v-pw)(\nabla\u)\,\vert\rmd\u\vert_{v,w}^{p-2}\,\d\mathfrak{m}_v.
    \end{align*}

    In the first line, we have used Proposition \ref{Prop: vertical derivative}. The second inequality is a direct application of Leibniz's rule {\cite[Prop.\ 4.11]{beran-braun-calisti-gigli-mccann-ohanyan-rott-samann+-}}. In the third equality we have applied the chain rule from {\cite[Prop.\ 4.11]{beran-braun-calisti-gigli-mccann-ohanyan-rott-samann+-}}. To be precise, even though this result would require the exponential map to be Lipschitz continuous, we can still adapt the proof to our particular case, since we are working with bounded perturbations. Finally, the last inequality is a consequence of $T\in\smash{\square_p\u\resmes U}$.
\end{proof}

\appendix

\section{Comparison with other notions of conformal changes}\label{Sec: appendix}

In this section, we study the compatibility of our conformal time separation function introduced in Definition \ref{Def:Conformal trafo} with that established by Manzano--Mosani--Sämann--Zoghlami \cite{manzano-mosani-samann-zoghlami2025}. A conformal transformation on Lorentzian pre-length spaces previously constructed by Ebrahimi--Vatandoost--Pourkhandani \cite{ebrahini-vatandoost-pourkhandani2023} fails to satisfy the reverse triangle inequality.

In what follows, we describe the construction in \cite{manzano-mosani-samann-zoghlami2025}. For this purpose, we switch to the framework of Lorentzian pre-length spaces introduced by Kunzinger--S\"amann \cite{kunzinger-samann2018}. We briefly review their setup.

\begin{definition}
    Let $\mms$ be a set and $\leq,\ll$ two transitive relations on $\mms$ such that $\leq$ is reflexive and $\ll\subset\leq$. Let $\sfd$ be a metric on $\mms$ and $l_+:\mms^2\to[0,+\infty]$ be a map satisfying
    \begin{enumerate}[label=(\roman*)]
        \item $l_+$ is lower semicontinuous with respect to the metric topology induced by $\sfd$,
        \item $l_+$ satisfies the reverse triangle inequality, and
        \item $l_+(x,y)=0$ if $x\nleq y$ and $l_+(x,y)>0$ if and only if $x\ll y$.
    \end{enumerate}
    The structure $(\mms,\sfd,\ll,\leq,l_+)$ is called \emph{Lorentzian pre-length space}.
\end{definition}

The relations $J$, $I$, $J^+(x)$, $I^+(x)$ are defined as usual.

A curve $\gamma:[0,1]\to\mms$ is called \emph{causal} (resp.\ \emph{timelike}) if it is locally Lipschitz and $\gamma_s\leq\gamma_t$ (resp.\ $\gamma_s\ll\gamma_t$) for all $s< t$.  Note the regularity assumption for causal curves in this framework, as opposed to our lower regularity requirement of left-continuity in the context of forward metric spacetimes.

For any causal curve $\gamma:[0,1]\to\mms$ and any partition $\sigma=\{t_0=0<t_1<\dots<t_m=1\}$ of $[0,1]$, we define the \emph{variation} of $\gamma$ with respect to $\gamma$ as
   \begin{equation*}
        V_{\sigma}(\gamma):=\sum_{i=0}^{m-1}\max_{t\in[t_i,t_{i+1}]}l_+(\gamma_{t_i},\gamma_{t_{i+1}}),
    \end{equation*}
    and use it to define the \emph{$l$-length} of $\gamma$ as
    \begin{equation*}
    L^{l}(\gamma):=\inf\big\{V_{\sigma}(\gamma):\ \sigma\text{ is a partition of }[0,1]\big\}.
\end{equation*}

We say a Lorentzian pre-length space is \emph{intrinsic} if 
\begin{align*}
     l_{+}(x,y)&=\sup\big\{\{0\}\cup\{L^l(\gamma):\ \gamma\text{ is a causal curve from $x$ to $y$}\}\big\}.
\end{align*}

We now introduce a causality condition that we will adopt throughout this section.

\begin{definition}[Quasi-strong causality]
    A metric spacetime $(\mms,\bdtau,l)$ is said to be \emph{quasi-strongly causal} if for all $x\in\mms$ and for every neighbourhood $U$ of $x$ there exists a neigbourhood $V$ of $x$, $V\subseteq U$, such that every $\gamma\in\CC([0,1];\mms)$ with $\gamma_0,\gamma_1\in V$ satisfies $\gamma([0,1])\subseteq U$.
\end{definition}

\begin{remark}
    Note that quasi-strong causality is implied by global hyperbolicity. Therefore, under a synthetic equivalence between the latter and order completeness, our setting of forward complete metric measure spacetimes would be included in the class of spaces considered by Manzano--Mosani--Sämann--Zoghlami \cite{manzano-mosani-samann-zoghlami2025}.
\end{remark}

\begin{remark}[On intrinsicness]\label{Rem: intrinsic}
Let $(\mms,\bdtau,l)$ be a metric spacetime, and consider its associated Lorentzian pre-length space $(\mms,\bdtau,\ll,\leq,l_+)$. For any $\gamma\in\LCC_{x,y}([0,1];\mms)$, the following inequality holds as a consequence of Theorem \ref{Th:Causal speed},
\begin{align}\label{Eq:intrinsic}
    \int_{[0,1]}\vert\dot\gamma_t\vert\,\d t\leq L^l(\gamma).
\end{align}

As a consequence, the preservation of intrinsicness between these two settings is unclear in general. Indeed, if $(\mms,\bdtau,l)$ is 1-intrinsic, it holds that
\begin{align*}
     l_{+}(x,y)&=\sup\bigg\{\{0\}\cup\Big\{\int_{[0,1]}\vert\dot{\gamma}_t\vert\,\d t:\ \gamma\in\LCC_{x,y}([0,1];\mms)\Big\}\bigg\}\\&\leq\sup\big\{\{0\}\cup\{L^l(\gamma):\ \gamma\in\LCC_{x,y}([0,1];\mms)\}\big\}\leq l_+(x,y).
\end{align*}
However, note that this is not enough to conclude intrinsicness of $(\mms,\bdtau,\ll,\leq,l_+)$, since the class of curves is $\LCC_{x,y}([0,1];\mms)$, which is strictly bigger that the class of causal curves in the sense of Kunzinger--S\"amann.

On the other hand, assume that $(\mms,\bdtau,\ll,\leq,l_+)$ is intrinsic. Then, it holds that
\begin{align*}
     l_{+}(x,y)&=\sup\big\{\{0\}\cup\{L^l(\gamma):\ \gamma\text{ is a causal curve from $x$ to $y$}\}\big\}\\
    &=\sup\big\{\{0\}\cup\{L^l(\gamma):\ \gamma\in\LCC_{x,y}([0,1];\mms)\}\big\},
\end{align*}
where the last inequality follows from the fact that we are considering a bigger class of curves, together with a simple application of the reverse triangle inequality. Therefore, we obtain that
\begin{align*}
    l_{+}(x,y)&=\sup\big\{\{0\}\cup\{L^l(\gamma):\ \gamma\in\LCC_{x,y}([0,1];\mms)\}\big\}\\
    &\geq \sup\bigg\{\{0\}\cup\Big\{\int_{[0,1]}\vert\dot{\gamma}_t\vert\,\d t:\ \gamma\in\LCC_{x,y}([0,1];\mms)\Big\}\bigg\},
\end{align*}
which does not allow to obtain any conclusion about the 1-intrinsicness of the corresponding metric measure spacetime.
\end{remark}

Let $(\mms,\bdtau,\ll,\leq,l_+)$ be an intrinsic and quasi-strongly causal Lorentzian pre-length space, and let $(\mms,\bdtau,l)$ be its associated metric spacetime. Following the discussion in Remark \ref{Rem: intrinsic}, we will further assume that $(\mms,\bdtau,l)$ is 1-intrinsic. 

Let $w\in\CC(\mms)$ be the $\log$-conformal factor from Definition \ref{Def:Conformal trafo}. For any (locally Lipschitz) causal curve $\gamma:[0,1]\to X$ and any partition $\sigma$ of $[0,1]$, we define the \emph{conformal variation of $\gamma$ with respect to the $\log$-conformal factor $w$} {\cite[Def.\ 3.2]{manzano-mosani-samann-zoghlami2025}} as
    \begin{equation}\label{eq: conf variation}
        V_{w,\sigma}(\gamma):=\sum_{i=0}^{m-1}\sup_{t\in[t_i,t_{i+1}]}\rme^{w(\gamma_t)}\,l(\gamma_{t_i},\gamma_{t_{i+1}}).
    \end{equation}
Note that \eqref{eq: conf variation} can also be established for left-continuous, not necessarily locally Lipschitz, causal curves, namely to any $\gamma\in\LCC([0,1];\mms)$. The \emph{conformal length of $\gamma$ with respect to the $\log$-conformal factor $w$} is
\begin{equation*}
    L_{w}^{l}(\gamma):=\inf\big\{V_{w,\sigma}(\gamma):\ \sigma\text{ is a partition of }[0,1]\big\}.
\end{equation*}

Using the conformal length of curves, the \emph{conformal time separation function} $l_{w,+}$ is introduced in the standard variational way,
\begin{equation}\label{eq: def l+}
    \begin{aligned}
         l_{w,+}(x,y):&=\sup\big\{\{0\}\cup\{L^l_{w}(\gamma):\ \gamma\text{ is a causal curve from $x$ to $y$}\}\big\}\\
    &=\sup\big\{\{0\}\cup\{L^l_{w}(\gamma):\ \gamma\in\LCC_{x,y}([0,1];\mms)\}\big\},
    \end{aligned}
\end{equation}
where the last equality holds by a simple use of the reverse triangle inequality of $l$. This notion of conformal time separation function is shown to satisfy the reverse triangle inequality, and to induce a Lorentzian pre-length space structure \cite{manzano-mosani-samann-zoghlami2025}.

In what follows, we study the compatibility of $l_{w,+}$ with Definition \ref{Def:Conformal trafo} after fixing $q=1$ and changing the class of admissible curves in the definition of Manzano--Mosani--S\"amann--Zoghlami \cite{manzano-mosani-samann-zoghlami2025} (cf.\ \eqref{eq: def l+}):
\begin{align*}
\rme^w\odot l(x,y) &:= \sup\!\Big\lbrace\int_{[0,1]}  \rme^{w(\gamma_t)}\,\big\vert\dot\gamma_t\big\vert\d t : \gamma\in \LCC_{x,y}([0,1];\mms)\Big\rbrace.
\end{align*}

\begin{theorem}[Compatibility of notions of conformal transformations]
    Let $(\mms,\bdtau,\ll,\leq,l_+)$ be an intrinsic and quasi-strongly causal Lorentzian pre-length space. Let $(\mms,\bdtau,l)$ be its associated metric spacetime, and assume that it is 1-intrinsic.  Then, for all $x,y\in\mms$, it holds that
    \begin{equation*}
        l_{w,+}(x,y)=(\rme^w\odot l)_+(x,y),
    \end{equation*}
    i.e.\ the notions of conformal transformations are equivalent in this setting.
\end{theorem}
\begin{proof}
Let $\gamma\in\LCC_{x,y}([0,1];\mms)$ and let $\sigma=\{t_0=0,\dots,t_m=1\}$ be a partition of $[0,1]$. Then,
\begin{align*}
    \int_{[0,1]}  \rme^{w(\gamma_r)}\,\big\vert\dot\gamma_r\big\vert\d r&= \sum_{i=0}^{m-1}\int_{[t_i,t_{i+1}]}  \rme^{w(\gamma_r)}\,\big\vert\dot\gamma_r\big\vert\d r\\
    &\leq \sum_{i=0}^{m-1}\sup_{t\in[t_i,t_{i+1}]}\rme^{w(\gamma_t)}\,\int_{[t_i,t_{i+1}]}  \big\vert\dot\gamma_r\big\vert\d r \\
    &\leq \sum_{i=0}^{m-1}\sup_{t\in[t_i,t_{i+1}]}\rme^{w(\gamma_t)}\,l(\gamma_{t_i},\gamma_{t_{i+1}}) \\
    &=V_{w,\sigma}(\gamma).
\end{align*}

Since the partition $\sigma$ was chosen arbitrarily,
\begin{align}\label{eq: comparison 1}
     \int_{[0,1]}  \rme^{w(\gamma_t)}\,\big\vert\dot\gamma_t\big\vert\d t\leq L_{w}^l(\gamma),
\end{align}
and taking suprema over all $\gamma\in\LCC_{x,y}([0,1];\mms)$ in both sides of \eqref{eq: comparison 1} yields
\begin{align}\label{eq: comparison 2}
   \rme^w\odot l(x,y)\leq l_{w,+}(x,y).
\end{align}

We show now the other inequality under intrinsicness and quasi-strong causality. Let $\gamma\in\CC_{x,y}([0,1];\mms)$. Note that continuity of $\gamma$ implies that $\gamma([0,1])$ is compact in $\mms$. Fix $\varepsilon>0$, and for every $x\in\mms$, fix an open neighbourhood $U_x$ given by the definition of continuity of $\rme^w$, i.e.\ if $y\in U_x$ then $\vert\rme^{w(y)}-\rme^{w(x)}\vert<\varepsilon$. Using quasi-strong causality, we obtain a new neighbourhood $V_x\subset U_x$ such that for every causal curve $\eta\in\CC([0,1];\mms)$ with $\eta_0,\eta_1\in V_x$ it holds that $\eta\in\CC([0,1];U_x)$. Note that $\{V_{\gamma_t}\}_{t\in[0,1]}$ is an open cover of $\gamma([0,1])$, thus there exists a finite subcover $\{V_{\gamma_{t_i}}\}_{i=1,\dots,N}$, where we assume that $t_i<t_{i+1}$ for all $i=1,\dots,N$. Consider a partition $\sigma^{\varepsilon}=\{0=s_0,\dots,s_m=1\}$ of [0,1] with $\{t_i\}_{i=1,\dots,N}\subset\sigma^{\varepsilon}$ and satisfying the following property: for any $j\in\{0,\dots,m\}$, there exists $i\in\{1,\dots,N\}$ such that $\gamma_{s_j},\gamma_{s_{j+1}}\in V_i$ and $J(\gamma_{s_j},\gamma_{s_{j+1}})\subset U_i$. Indeed, letting $\delta^{\varepsilon}>0$ be the Lebesgue number of $\gamma([0,1])$ and the open cover $\{V_{\gamma_{t_i}}\}_{i=1,\dots,N}$, it suffices to impose the mesh of $\sigma^{\varepsilon}$ to be less than $\delta^{\varepsilon}$. Then, we can compute the conformal variation of $\gamma$ with respect to the partition $\sigma^{\varepsilon}$,
\begin{align*}
    V_{w,\sigma^{\varepsilon}}(\gamma)&=\sum_{j=0}^{m-1}\max_{s\in[s_j,s_{j+1}]}\rme^{w(\gamma_s)}\,l(\gamma_{s_j},\gamma_{s_{j+1}})\\
    &=\sum_{j=0}^{m-1}\max_{s\in[s_j,s_{j+1}]}\rme^{w(\gamma_s)}\,\sup\Big\{\int_{[s_j,s_{j+1}]}\vert\dot{\eta}_r\vert\,\d r:\ \eta\in\LCC_{\gamma_{s_j},\gamma_{s_{j+1}}}([0,1];\mms)\Big\}\\
    &=\sum_{j=0}^{m-1}\sup\Big\{\int_{[s_j,s_{j+1}]}\max_{s\in[s_j,s_{j+1}]}\rme^{w(\gamma_s)}\,\vert\dot{\eta}_r\vert\,\d r:\ \eta\in\LCC_{\gamma_{s_j},\gamma_{s_{j+1}}}([0,1];\mms)\Big\}\\
    &\leq\sum_{j=0}^{m-1}\sup\Big\{\int_{[s_j,s_{j+1}]}(\rme^{w(\eta_r)}+\varepsilon)\,\vert\dot{\eta}_r\vert\,\d r:\ \eta\in\LCC_{\gamma_{s_j},\gamma_{s_{j+1}}}([0,1];\mms)\Big\}\\
    &\leq\sup\Big\{\int_{[0,1]}(\rme^{w(\eta_r)}+\varepsilon)\,\vert\dot{\eta}_r\vert\,\d r:\ \eta\in\LCC_{\gamma_0,\gamma_1}([0,1];\mms)\Big\}.
\end{align*}

Since finer partitions approximate the length functional better {\cite[Lem.\ 3.3]{manzano-mosani-samann-zoghlami2025}}, letting $\varepsilon\to0$,
\begin{align*}
    L^l_{w}(\gamma)\leq \rme^w\odot l(\gamma_0,\gamma_1).
\end{align*}
Since this can be established for any $\gamma\in\CC_{x,y}([0,1];\mms)$, it follows that
\begin{align*}
    l_{w,+}(x,y)\leq(\rme^w\odot l)_+(x,y),
\end{align*}
which concludes the proof.
\end{proof}

\begin{remark}
    Note that \eqref{eq: comparison 1} can be established without assuming that the original Lorentzian pre-length space $(\mms,\sfd,\leq,\ll,l_+)$ is intrinsic and quasi-strongly causal if one establishes both definitions for $\rme^w\odot l$ and $ l_{w,+}$ with respect to the same class of curves. In general, if we take different classes of curves, it is not clear how the two notions of conformal time separation functions are related. Indeed, while \eqref{eq: comparison 1} can always be established, \eqref{eq: comparison 2} does not follow immediately.
\end{remark}

The next example shows that both definitions do not agree in general if the metric spacetime is not intrinsic and quasi-strongly causal. %In particular, it shows that this discrepancy cannot be avoided even if the class of curves in the definition of $l_{w,+}$ \eqref{eq: def l+} is relaxed to $\LCC([0,1];\mms)$.

\begin{example}
    Consider the two-point metric spacetime $(\mms,l)$ as described in Example \ref{ex: sharpness}. As discussed therein, $\smash{\rme^w\odot}\,l(0,1)=0$ for every choice of $w\in\CC(\mms)$. On the other hand, taking, for example, $w:=0$, yields $l_{w,+}(0,1)=1$. Indeed, as discussed in Example \ref{ex: sharpness}, every $\gamma\in\LCC_{0,1}([0,1];\mms)$ jumps exactly once. Then, for any partition $\sigma$ of the interval [0,1], there exists a unique subinterval in which this jumps takes place. Therefore, the conformal variation in this case is
    \begin{align*}
        V_{w,\sigma}(\gamma)=\sum_{i=0}^{m-1}l(\gamma_{t_i},\gamma_{t_{i+1}})=1.
    \end{align*}
    Hence, $l_{w,+}(0,1)=1>0=\smash{\rme^w\odot}\,l(0,1)$.
\end{example}

\addtocontents{toc}{\protect\setcounter{tocdepth}{1}}

\subsection*{AI declaration} Generative AI tools were used only in the late stages of this work to check the proofs for gaps and errors, and to edit the text for language and clarity. They did not contribute to the research questions, the main ideas or the mathematical arguments. Every argument in the paper has been checked by the authors themselves. The authors take full responsibility for the content of this article.

\subsection*{Conflict of interest statement} The author has no conflicts of interest to declare that are relevant to the content of this article.

\subsection*{Data availability statement} Data sharing is not applicable to this article as no new data were created or analyzed in this study.

\bibliographystyle{amsrefs}
\bibliography{library}

\end{document}